\documentclass[11pt]{amsart}
\usepackage[T1]{fontenc}
\usepackage{lmodern,amsmath,amssymb,amsthm,mathtools}
\usepackage[margin=1.12in]{geometry}
\usepackage[hidelinks]{hyperref}
\hypersetup{
  pdftitle={Special values of zeta functions, higher Fitting ideals and the Birch--Tate formula for tori},
  pdfauthor={Xuyang Chen}
}
\newtheorem{theorem}{Theorem}[section]
\newtheorem{proposition}[theorem]{Proposition}
\newtheorem{lemma}[theorem]{Lemma}
\newtheorem{corollary}[theorem]{Corollary}
\newcommand{\Z}{\mathbb Z}
\newcommand{\Q}{\mathbb Q}
\newcommand{\OO}{\mathcal O}
\newcommand{\Gal}{\operatorname{Gal}}
\newcommand{\Spec}{\operatorname{Spec}}
\newcommand{\cha}{\operatorname{char}}
\newcommand{\Det}{\operatorname{Det}}
\newcommand{\Het}{H_{\mathrm{\acute et}}}

\title[Special values and higher Fitting ideals]{Special values of zeta functions, higher Fitting ideals and the Birch--Tate formula for tori}
\author{Xuyang Chen}
\email{xuyangchen19@fudan.edu.cn}
\date{}
\begin{document}
\begin{abstract}
We deduce the Birch--Tate conjecture and the rank-zero Lichtenbaum formulas for totally real number fields from Kurihara's equivariant Iwasawa main theorem and the calculations of Kolster and Rognes--Weibel. We prove a Fitting ideal refinement of the Coates--Sinnott conjecture for arbitrary abelian extensions of number fields, with explicit factors at $2$ determined by the real places. The equality holds both for the even algebraic $K$-groups and, with the corresponding factors, for \'etale cohomology. At odd primes, restriction to residue fields proves Yin's higher Fitting ideal equalities. An analogue for the Selmer modules of Gambheera--Popescu is proved. Finally, we prove Yamazaki's generalized Birch--Tate conjecture for tori split by totally real fields.
\end{abstract}
\maketitle
\section{Introduction}

Let $F$ be a number field, with ring of integers $\OO_F$ and absolute Galois group $G_F=\Gal(\overline F/F)$ for an algebraic closure $\overline F$. We write $K_j(A)$ for Quillen's algebraic $K$-group in degree $j$ of a ring $A$. The notation $\#A$ denotes the cardinality of a finite set. For an abelian group $M$ write $M[m]$ for the kernel of multiplication by a positive integer $m$, $M_{\rm tors}$ for the torsion subgroup and $M\{p\}$ for the $p$-primary torsion subgroup at a prime $p$. We write $\Z/m$ for $\Z/m\Z$. For a place $v$ of $F$, write $F_v$ for the completion. If $v$ is finite, write $k(v)$ for its residue field and $Nv=\#k(v)$. The set of places above $p$ is denoted by $S_p$.

The Dedekind zeta function $\zeta_F(s)$ is the meromorphic continuation of
\[
 \sum_{0\ne\mathfrak a\subseteq\OO_F}(\#(\OO_F/\mathfrak a))^{-s}
 \qquad\bigl(\operatorname{Re}(s)>1\bigr),
\]
where $\mathfrak a$ ranges over the nonzero ideals of $\OO_F$. A number field is totally real if all its embeddings in $\mathbb C$ have image in $\mathbb R$. For such a field, the functional equation and the rationality theorem of Klingen and Siegel give nonzero rational values at all negative odd integers.

For a positive integer $m$ let $\mu_m$ be the group of $m$th roots of unity. At each prime $p$ the action on the $\mu_{p^a}$ defines the cyclotomic character $\kappa_p\colon G_F\to\Z_p^\times$. For an integer $n$, the rank-one module $\Z_p(n)$ has action $\kappa_p^n$, and $\Q_p(n)$ and $\Q_p/\Z_p(n)$ are obtained by tensoring over $\Z_p$ with $\Q_p$ and $\Q_p/\Z_p$, respectively. For any $p$-adic Galois module $M$, the notation $M(n)$ means tensoring with $\Z_p(n)$ with diagonal action. Write
\[
 \Q/\Z(n)=\bigoplus_p\Q_p/\Z_p(n),\qquad
 W_n(F)=H^0(F,\Q/\Z(n)),\qquad
 w_n(F)=\#W_n(F)\quad(n\ge1).
\]
Here $H^i(F,-)$ denotes continuous cohomology of $G_F$, with $H^0$ the group of invariants. We use the analogous notation for other fields, including completions and residue fields. If $W_n(F)$ contains an element of order $p^b$, the exponent of the image of $G_F$ in $(\Z/p^b)^\times$ divides $n$. Its index divides $[F:\Q]$, so the exponent of $(\Z/p^b)^\times$ divides $n[F:\Q]$. This bounds $p$ and $b$ and proves finiteness. We write $H^i_{\rm et}(A,-)$ for the \'etale cohomology of the spectrum $\Spec A$ of a ring $A$, with continuous cohomology for the $p$-adic coefficients.

\subsection{Birch--Tate and the Lichtenbaum formulas at negative odd integers}\label{introbt}

The analytic class number formula expresses the leading coefficient of $\zeta_F$ at zero in terms of the class group, the unit regulator and the roots of unity. For $F$ totally real of degree $d=[F:\Q]$, Birch and Tate conjectured the formula
\[
 \zeta_F(-1)=(-1)^d\,\frac{\#K_2(\OO_F)}{w_2(F)}.
\]
Tate's account of his 1970 Congress lecture \cite[\S4, (29)]{TateSymbols} records the conjecture alongside the function-field analogue and the numerical evidence of Birch and Atkin for real quadratic fields.

Lichtenbaum \cite{Lichtenbaum72,Lichtenbaum73} proposed analogous formulas at all negative odd integers. For a prime $p$ write $X_p=\Spec\OO_F[1/p]$ and $D_p(n)=\Q_p/\Z_p(n)$. The notation $x\sim_p y$ for $x,y\in\Q_p^\times$ means $v_p(x)=v_p(y)$, with $v_p(p)=1$. The value assertions of \cite[Conjectures 1.4 and 1.5]{Lichtenbaum73} predict at odd $p$, for even $n\ge2$,
\[
 \zeta_F(1-n)\sim_p
 \frac{\#H^1_{\rm et}(X_p,D_p(n))}{\#H^0_{\rm et}(X_p,D_p(n))}.
\]
Conjecture 1.4 concerns $n=2$. Conjecture 1.5 also predicts vanishing in degrees at least two. Conjecture 1.7, attributed to Serre, asks that $w_n(F)\zeta_F(1-n)$ be an integer, a consequence of the congruences of Deligne--Ribet \cite{DR}. Conjecture 2.4 gives the absolute value up to a power of $2$ as
\[
 \frac{\#K_{2n-2}(\OO_F)}{\#K_{2n-1}(\OO_F)} ,
\]
and Conjecture 2.5 supplies the odd-primary comparison via Chern class maps. Both $K$-groups in this quotient are finite by Quillen's finite generation theorem and Borel's rank theorem \cite{BorelRank}, \cite[VI, \S8]{Weibel}.

Mazur and Wiles \cite{MazurWiles} proved the main conjecture of cyclotomic Iwasawa theory over $\Q$ at odd primes. Wiles \cite[Theorem 1.6]{Wiles} obtained the main theorem over general totally real fields at odd primes. This gives the odd-primary cohomological value formula. The Quillen--Lichtenbaum comparison, a consequence of the norm residue theorem, gives the corresponding formula in algebraic $K$-theory \cite[VI, \S8]{Weibel}. In weight two, Tate's calculation already gives the comparison needed for Birch--Tate \cite[VI, Conjecture 8.6 and the discussion following it]{Weibel}.

At $2$, Kolster \cite{Kolster} related Birch--Tate to the classical $2$-adic main conjecture, and his appendix to Rognes--Weibel \cite[Theorem A.1]{RW} treated the higher cohomological formulas. Greither \cite{Greither92} proved main-conjecture cases at $2$ for abelian base fields, and Birch--Tate was known when $F/\Q$ is abelian \cite[VI, discussion of Conjecture 8.6]{Weibel}. Rognes and Weibel \cite[Theorems 0.1 and 0.6]{RW} computed the effect of real places on the comparison with algebraic $K$-theory.

The Brumer--Stark results of Dasgupta and Kakde \cite{DK} and of Dasgupta, Kakde, Silliman and Wang \cite{DKSW} enter Kurihara's equivariant main theorem \cite[Theorem 4.1]{Kurihara}, which gives the required classical equality at $2$ for every totally real base. Combining these results gives Theorem~\ref{main}. In even weight the exact factor multiplying the quotient of full $K$-group orders is $2^d$. Proposition~\ref{realvanishing} calculates the higher ordinary \'etale cohomology at $2$, where the real places contribute one copy of $\Z/2$ each in odd degrees at least three.

\subsection{Leading terms and the regulator in Lichtenbaum's question}\label{introreg}

For general $F$ write $r_1$ for the number of real embeddings and $r_2$ for the number of pairs of conjugate complex embeddings. For $n\ge2$, let $d_n=\operatorname{rank}K_{2n-1}(\OO_F)$, which is $r_2$ for even $n$ and $r_1+r_2$ for odd $n$ by Borel's theorem. The functional equation gives the same order of vanishing at $s=1-n$. Let $\zeta_F^*(1-n)$ be the coefficient of $(s+n-1)^{d_n}$ in the Taylor expansion there.

The spherical regulator $R_n^{\rm Lich}(F)$ is the covolume obtained from the free part of $K_{2n-1}(\OO_F)$ by using the Hurewicz images in the stable special unitary group and its quotient by the stable special orthogonal group \cite[Definition 9.10]{Burgos}. Lichtenbaum \cite[Question 4.2]{Lichtenbaum73} asks when one has
\[
 |\zeta_F^*(1-n)|=
 \frac{\#K_{2n-2}(\OO_F)}{\#K_{2n-1}(\OO_F)_{\rm tors}}\,R_n^{\rm Lich}(F).
\]
Borel's theorem makes $|\zeta_F^*(1-n)|/(\pi^{d_n}R_n^{\rm Lich}(F))$ a nonzero rational number \cite[Theorem 9.12]{Burgos}. Thus in positive rank the transcendence of $\pi$ precludes the proposed equality in the spherical normalization. In rank zero Theorem~\ref{main} gives the correction factor $2^{[F:\Q]}$.

Lichtenbaum's later formulation uses the cohomology of a weight complex \cite[\S8]{Lichtenbaum84}. In the number-ring case Flach and Morin \cite[\S5.8.3, (88)]{FlachMorin} use the \'etale hypercohomology of Bloch's cycle complex and the Beilinson regulator, measured against a lattice with one coordinate for each archimedean place in the relevant parity. Their Proposition 5.35 gives this leading-term formula for fields abelian over $\Q$. Section~\ref{regulators} states the motivic formula with its lattice and explains the factors needed when one uses the regulator on algebraic $K$-groups.

\subsection{The Coates--Sinnott conjecture and its Fitting ideal refinement}\label{introcs}

Let $E/F$ be a finite abelian extension with group $G=\Gal(E/F)$ and let $S$ be a finite set of places of $F$ containing the infinite places and every finite place ramified in $E$. In any extension of $F$ we use $S$ also for the set of places lying over it. Write $\OO_{E,S}$ for the ring of $S$-integers, the elements of $E$ integral at the finite places outside $S$. Let $G_S(E)$ be the Galois group of the maximal extension of $E$ unramified outside $S$. For a complex character $\chi$ of $G$, let $L_S(s,\chi)$ be the Artin $L$-function with Euler factors at $S$ omitted. Its factor at $v\notin S$ is $(1-\chi(\sigma_v)(Nv)^{-s})^{-1}$, where $\sigma_v$ is arithmetic Frobenius, acting on the residue field by the $Nv$th-power map. For $n\ge2$ the equivariant special value $\Theta_S(1-n)\in\Q[G]$ is the unique element whose value under $\chi$ is $L_S(1-n,\chi^{-1})$ for every $\chi$.

For a commutative ring $R$ and an $R$-module $M$, write $\operatorname{Ann}_R(M)=\{a\in R:aM=0\}$. Coates and Sinnott \cite[Conjecture 1]{CS} originally formulated their conjecture for abelian extensions of $\Q$, without requiring the extension field to be totally real. For $E/\Q$ of conductor $f$, the least positive integer with $E\subseteq\Q(\mu_f)$, write $(a,E)$ for the automorphism induced by $\zeta\mapsto\zeta^a$ on the $f$th roots of unity, where $(a,f)=1$. Their conjecture in weight $n\ge2$ asserts that, for every positive integer $b$ prime to $f$, the element $w_n(\Q)(b^n-(b,E))\Theta_{S_f}(1-n)$ annihilates $K_{2n-2}(\OO_E)$, where $S_f$ consists of the infinite place and the primes dividing $f$. In \cite[\S3]{CS} they suggested a generalization over arbitrary totally real base fields. The Coates--Sinnott conjecture in the formulation of \cite[Conjecture 1.4]{JN} is the inclusion
\[
 \operatorname{Ann}_{\Z[G]}\bigl(K_{2n-1}(\OO_E)_{\rm tors}\bigr)
 \,\Theta_S(1-n)
 \ \subseteq\ \operatorname{Ann}_{\Z[G]}K_{2n-2}(\OO_{E,S}).
\]
This is an analogue of Stickelberger annihilation for ideal class groups. The special value is initially in the rational group ring. The integrality theorems of Cassou-Nogu\`es \cite{CassouNogues} and Deligne--Ribet \cite{DR} concern products of such special values with denominator-clearing factors. The integrality of the product on the left will also follow from the formula below. The conjecture concerns its action on the finite even $K$-group. Neither $E$ nor $F$ is required to be totally real. The case in which $F$ has a complex place is vacuous by the functional equation. For a totally real base the extension field may still have complex places.

For a finite presentation $R^a\xrightarrow{B}R^b\to M\to0$ and $r\ge0$, the $r$th Fitting ideal $\operatorname{Fitt}^r_R(M)$ is generated by the minors of size $b-r$ of $B$. It is the unit ideal for $r\ge b$ and zero when a required positive size exceeds the dimensions of $B$. It is independent of the presentation and commutes with extension of scalars. In particular the zeroth Fitting ideal is contained in the annihilator and agrees with it for a cyclic module.

For any prime $p$, put $R=\Z_p[G]$ and write $W_{n,p}(E)=H^0(E,\Q_p/\Z_p(n))$. The coefficient sequence for $\Z_p(n)$ identifies $W_{n,p}(E)$ with the torsion in $H^1_{\rm et}(\OO_E[1/p],\Z_p(n))$, since the rational degree-zero group vanishes. Popescu \cite[Conjecture 1.3]{PopescuCS} formulates the cohomological conjecture as the inclusion
\[
 \operatorname{Ann}_R(W_{n,p}(E))\Theta_S(1-n)\subseteq
 \operatorname{Ann}_R H^2_{\rm et}(\OO_E[1/p],\Z_p(n))
\]
for every prime $p$, including $2$. His Conjecture 1.9 is the $K$-theoretic formulation at odd primes.

Suppose $F$ is totally real. For a real place $v$ of $F$, let $c_v\in G$ be the complex conjugation at a place of $E$ above $v$, and put $c_v=1$ if that place is real. Since $G$ is abelian, this element is independent of the chosen place above $v$. For $n\ge2$ define the rational idempotent
\[
 e_n=\prod_{v\text{ real in }F}\frac{1+(-1)^n c_v}{2}\in\Q[G].
\]
If $F$ has a complex place, set $e_n=0$. The functional equation forces the special value $\Theta_S(1-n)$ to be supported on the characters selected by $e_n$. Let $s=s(E/F)$ be the number of real places of $F$ becoming complex in $E$, and let $t=t(E/F)$ be the number remaining real. Put
\[
 a_n=a_n(E/F)=\begin{cases}s+t,&n\equiv0\pmod4,\\s,&\text{otherwise}.\end{cases}
\]
At odd primes the known Fitting ideal refinement is
\begin{equation}\label{csref}
 \operatorname{Ann}_{R}(W_{n,p}(E))\,\Theta_S(1-n)
 =e_n\operatorname{Fitt}^0_R H^2_{\rm et}(\OO_{E,S}[1/p],\Z_p(n)).
\end{equation}
For a CM field, meaning a totally imaginary quadratic extension of a totally real field, the nontrivial complex conjugations coincide when the base is totally real; the idempotent is then $(1+(-1)^n j)/2$, with $j$ complex conjugation. At $2$ the idempotent need not belong to $\Z_2[G]$, and the equality requires a real-place factor.

The cyclotomic $\Z_p$-extension $E_\infty/E$ is obtained by composing $E$ with the unique $\Z_p$-extension of $\Q$ inside $\bigcup_{a\ge1}\Q(\mu_{p^a})$. For a profinite group $\mathcal G$ write $\Z_p[[\mathcal G]]=\varprojlim_{a,U}(\Z/p^a)[\mathcal G/U]$ for its completed group ring, where $a\ge1$ and $U$ ranges over open normal subgroups. The cyclotomic Iwasawa $\mu$-invariant of $E$ is the length of the inverse limit of the $p$-primary class groups, taken under norms, after localization at the prime $(p)$ of $\Z_p[[\Gal(E_\infty/E)]]$. Equivalently it is the exponent of $p$ in the characteristic series of that module. Section~\ref{iwsec} recalls the definition of characteristic ideal by local lengths.

Burns and Greither \cite[\S6]{BurnsGreither} computed related Fitting ideals by equivariant Weierstrass preparation under Iwasawa hypotheses. Greither and Popescu \cite[\S6]{GreitherPopescu} proved the displayed refinement using the Tate modules of their abstract $1$-motives under the hypothesis that the cyclotomic $\mu$-invariant of $E(\mu_p)$ vanishes. Ferrero and Washington \cite{FerreroWashington} give this vanishing when $E$ is abelian over $\Q$. Johnston and Nickel \cite[Corollary 12.6]{JN} and Gambheera and Popescu \cite[\S7.3]{GambheeraPopescu} obtained the odd-primary equality without that hypothesis. At $2$, Taleb \cite[Theorem 5.10 and Corollary 5.11]{Taleb} proved the annihilation statement for totally real extensions under main-conjecture and vanishing hypotheses, including the unconditional case of fields abelian over $\Q$. Kolster and Taleb \cite{KolsterTaleb} treated certain CM extensions and cases where the group ring is a maximal order.

Theorem~\ref{cscohgeneral} proves the cohomological Fitting ideal equality at every prime for arbitrary abelian extensions: the right side of \eqref{csref} is replaced by $2^s e_n\operatorname{Fitt}^0_R H^2_{\rm et}(\OO_{E,S}[1/p],\Z_p(n))$. Theorem~\ref{csintegral} gives the corresponding formula over the integral group ring,
\[
 \operatorname{Ann}_{\Z[G]}W_n(E)\Theta_S(1-n)
 =2^{a_n}e_n\operatorname{Fitt}^0_{\Z[G]}K_{2n-2}(\OO_{E,S}).
\]
For an extension of totally real fields and even $n$ this gives the factor $1$ or $2^{[F:\Q]}$, according as $n\equiv2$ or $0\pmod4$. To obtain the formula at $2$ for an arbitrary abelian extension, we pass to the quotient of the group ring on which the complex conjugations act with the prescribed signs. After an additional quadratic twist in odd weights, we specialize Kurihara's determinant over the totally real subfield. The kernel and image of corestriction in degree two give an exact sequence whose last term consists of the contributions of the real places becoming complex. The extra factor in weights divisible by four comes from the real-place restriction in the Rognes--Weibel comparison. Since $2^{a_n}e_n$ belongs to $\Z[G]$, Corollary~\ref{csorigcor} deduces the Coates--Sinnott conjecture with the zeroth Fitting ideal in place of the annihilator on the right. No vanishing hypothesis for a cyclotomic $\mu$-invariant is needed.

\subsection{Yin's higher Coates--Sinnott conjectures}\label{introhigher}

Kurihara \cite{Kurihara03} used special values over auxiliary fields to compute higher Fitting ideals of character components of class groups. Stone \cite[Conjecture 2.9 and Corollary 4.7]{Stone} proved the corresponding formula for the indicated character components of cyclotomic class-group Iwasawa modules over $\Q$. Snellman \cite[\S4.6]{Snellman} studied a related description for the Tate modules of Greither and Popescu. In his 2024 thesis, Yin \cite[\S\S3.2 and 4.2--4.3]{Yin} proposed formulations using the higher Fitting ideals of \'etale cohomology.

Use $K/F$ for an abelian CM extension of a totally real field. Put $G=\Gal(K/F)$, $R=\Z_p[G]$ and $e=e_n$ for an odd prime $p$ and $n\ge2$. For a finite $S$ containing the infinite, ramified and $p$-adic places, put $H=eH^2_{\rm et}(\OO_{K,S},\Z_p(n))$. Write $\mathcal K=K_\infty$ for the cyclotomic tower, $\Gamma=\Gal(\mathcal K/K)$, $\mathcal G=\Gal(\mathcal K/F)$ and $\Lambda_K=\Z_p[[\mathcal G]]$ for the completed group ring. The superscripts $+$ and $-$ indicate the eigenspaces of complex conjugation with eigenvalues $1$ and $-1$, respectively.

For a nonempty finite set $T$ of finite places disjoint from $S$, Greither and Popescu associate an abstract $1$-motive $\mathcal M^{\mathcal K}_{S,T}$ to the ray class groups with congruences at $T$ and the divisors at $S$ away from $p$. Write $V_T$ for the minus part of its Tate module, the inverse limit of its $p^a$-torsion under multiplication by $p$. Formula \eqref{gpdefinition} describes this torsion by Kummer theory. Put $B_T=V_T(n-1)_\Gamma$, where the subscript denotes coinvariants, the quotient by the closed subgroup generated by differences under the $\Gamma$-action. If $\mu_p\not\subseteq K$, we use the twist over $K(\mu_p)$ followed by descent as in Section~\ref{highercs}.

Yin's Conjecture 4.2, the module-theoretic higher Coates--Sinnott conjecture, asks whether for every $r\ge1$
\[
 \operatorname{Fitt}^r_R(H)=\sum_T\operatorname{Fitt}^r_R(B_T)
\]
under the vanishing of the cyclotomic $\mu$-invariant of $K(\mu_p)$. The sum is the ideal generated by all the summands. The case $r=0$ follows from the zeroth Fitting ideal formula. When $K$ contains $\mu_p$, let $\omega$ be the Teichm\"uller character, the lift of $\kappa_p\bmod p$ to roots of unity of order dividing $p-1$. The exceptional character in weight $n$ is $\omega^n$ on the prime-to-$p$ part of $G$. Yin \cite[Theorem 6.1 and \S6.5]{Yin} proves equality off this component and obtains equality there after specialization to each character. Theorem~\ref{highermodule} proves equality on the entire component and shows that singleton sets $T$ suffice. In his Appendix A, Yin proposes using Selmer modules to remove the vanishing hypothesis. Theorem~\ref{selmerhigherthm} proves the equality for the Selmer modules of Gambheera and Popescu for arbitrary $\mu$.

There is also a conjecture before passing to coinvariants. Let $X_S^+$ be the plus part of the Galois group of the maximal abelian pro-$p$ extension of $\mathcal K$ unramified outside $S$. A pro-$p$ group is an inverse limit of finite $p$-groups. Write $Y=(X_S^+(-n))^*$, where the star denotes the $\Z_p$-linear dual with action $(g f)(x)=f(g^{-1}x)$. Yin's Conjecture 6.1 asks for the equality over $\Lambda_K$ of the $r$th Fitting ideal of $Y$ with the sum of the $r$th Fitting ideals of $V_T(n-1)$. Conjecture 6.2 asks for the corresponding equality after character specialization when $K\cap F_\infty=F$. Theorem~\ref{yin61} proves both.

The analytic formulations prescribe generators from auxiliary $L$-values. Assume $\mu_p\subseteq K$. The auxiliary fields are $L=KL_0$ with $L_0/F$ abelian, totally real, unramified at $T$ and linearly disjoint from $\mathcal K$ over $F$. For integers $N,s\ge1$ the auxiliary group is $\Gal(L_0/F)\simeq(\Z/p^{2N})^s$. With cyclic generators $\sigma_1,\ldots,\sigma_s$, the Kolyvagin derivatives in this formulation are coefficients in the variables $\sigma_i-1$ modulo $p^N$. The special values over $L$ omit the Euler factors at $S$ and at the newly ramified places. Smoothing at $v\in T$ multiplies by $1-(Nv)^n\sigma_v^{-1}$ in weight $1-n$, with Frobenius in the relevant Galois group.

Yin presents Conjecture 3.1 as the higher equivariant main conjecture of Popescu, Snellman and Stone. For fixed $T$ it uses coefficients of degree at most $r$ of the smoothed auxiliary values at zero, together with the base value, to describe $\operatorname{Fitt}^r_{\Lambda_K^-/p^N}(V_T/p^NV_T)$. Conjecture 3.2 is its twisted version in weight $1-n$ for $V_T(n-1)/p^NV_T(n-1)$ over $e\Lambda_K/p^N$. In Snellman's related theorem, the base class number is prime to $p$ and complex conjugation belongs to the decomposition group at every ramified or $p$-adic place. Under these hypotheses his theorem treats the components away from the Teichm\"uller character \cite[Definition 4.1 and Theorem 4.15]{Snellman}.

For the finite-layer conjecture, the augmentation ideal is the kernel of the group-ring map sending each group element to $1$. Conjecture 4.3 takes coefficients of products of unsmoothed values with elements of a cyclotomic twist of that ideal, then specializes to $eR/p^N$. It predicts the $r$th Fitting ideal of $H/p^NH$ there for sufficiently large $N$ and $r\le p^N$. Section~\ref{yinresolution} gives the defining ideals explicitly. Theorems~\ref{falsehemc} and \ref{falseyin43} show that the prescribed ideals can be proper even when the first Fitting ideal is the unit ideal, using $p=3$ and $K=\Q(\mu_3)$.

\subsection{Yamazaki's generalized Birch--Tate conjecture for tori}\label{introyama}

A torus $T$ over a field $K$ is an algebraic group that becomes a product of copies of the multiplicative group $\mathbb G_m$ over a finite separable extension, called a splitting field. Let $X_*(T)=\operatorname{Hom}_{\overline K}(\mathbb G_m,T_{\overline K})$ be its cocharacter lattice, with its natural Galois action. Here the homomorphisms are morphisms of algebraic groups after base change to $\overline K$. For a number field $K$, write $L_K(X_*(T),s)$ for the Artin $L$-function of the resulting representation on $X_*(T)\otimes_{\Z}\mathbb C$. For a split rank-one torus it is $\zeta_K(s)$.

Somekawa \cite{Somekawa} attached $K$-groups to tuples of semi-abelian varieties. In this paper we use the group $K^T(K)=K(K;T,\mathbb G_m)$, generated by symbols with entries in $T(E)$ and $E^\times$ for finite extensions $E/K$, subject to projection formulas and Weil reciprocity. Put
\[
 D_{T,p}=X_*(T)\otimes_{\Z}\Q_p/\Z_p(2),\qquad
 W_T(K)=H^0(K,X_*(T)\otimes_{\Z}\Q/\Z(2)).
\]
The group $W_T(K)$ is finite by restriction to a splitting field, over which the invariants are a product of copies of the invariants of $\Q/\Z(2)$. For a finite place $v$ let $I_v\subset G_{K_v}$ be inertia, the kernel of the map to the absolute Galois group $G_{k(v)}$ of the residue field. Yamazaki \cite[Definition 4.2]{Yamazaki} defines $K^T(\OO_K)$ as the direct sum over $p$ of the subgroups of $K^T(K)\{p\}$ whose local images in $H^1(K_v,D_{T,p})$ restrict to zero in $H^1(I_v,D_{T,p})$ at every finite $v$ away from $p$. The local maps are recalled in Section~\ref{yamasec}.

For $K$ totally real and $T$ split by a totally real field, Yamazaki \cite[Conjecture 1.1]{Yamazaki} predicts
\[
 |L_K(X_*(T),-1)|=\frac{\#K^T(\OO_K)}{\#W_T(K)}.
\]
For $T=\mathbb G_m$, this recovers Birch--Tate. Yamazaki \cite[Theorems 1.4 and 4.8]{Yamazaki} proves the formula up to a power of $2$ under the hypothesis that the symbol map to the hypercohomology of the cocharacter lattice tensored with Lichtenbaum's weight-two complex is an isomorphism. His Proposition 1.3 establishes that comparison for tori with a Galois splitting group whose Sylow subgroups are cyclic. Theorem~\ref{yamamot} gives the weight-two comparison needed for the formula for all tori split by totally real extensions. Its proof uses the motivic symbol of Kahn and Yamazaki \cite{KahnYamazaki,KahnYamazakiCorr} and a norm argument. A torsor under a torus is a variety with a simply transitive torus action over an algebraic closure. The norm argument produces an extension in which the torsor has a point and a specified field element is a norm. The cohomological ratio is invariant under isogenies, the surjective maps of tori with finite kernel. Artin induction and the ordinary Birch--Tate formula then give Theorem~\ref{yamamain} at every prime, which confirms the generalized Birch-Tate conjecture.

\section{Special values for totally real fields}\label{iwsec}
Throughout this section $F$ is totally real, $d=[F:\Q]$, and $n\ge2$ is even. Write $R_p=\OO_F[1/p]$, so that $X_p=\Spec R_p$.

Let $\Z_p(1)=\varprojlim_j\mu_{p^j}$, with transition maps given by taking $p$th powers. We use the Tate twists $\Z_p(n)=\Z_p(1)^{\otimes n}$ and $D_p(n)=\Z_p(n)\otimes_{\Z_p}(\Q_p/\Z_p)$ on $X_p$. Write
\[
 H^i_p(n)=\Het^i(\Spec R_p,\Z_p(n)).
\]
For even $n\geq2$ these groups in degrees $1,2$ are finite \cite[Theorem 0.1 and Appendix A]{RW}, \cite[VI, \S8]{Weibel}. The coefficient sequence
$0\to\Z_p(n)\to\Q_p(n)\to D_p(n)\to0$ gives
\begin{equation}\label{H1}
 \#H^1_p(n)=\#H^0(G_F,\Q_p/\Z_p(n))=\#\bigl(H^0(G_F,\Q/\Z(n))\{p\}\bigr).
\end{equation}
In fact $H^0(G_F,\Q_p(n))=0$ by the infinite cyclotomic image, and $H^1_p(n)\otimes\Q_p=0$ by finiteness. These facts give the isomorphism in degree one. The Galois action on the coefficients is unramified at finite primes away from $p$, so the fixed elements over $\Spec R_p$ are precisely those over $F$.

\begin{theorem}\label{main}
For every totally real number field $F$ of degree $d$ and every integer $a\geq1$,
\begin{equation}\label{Lintro}
 \zeta_F(1-2a)=(-1)^{ad}2^d
 \frac{\#K_{4a-2}(\OO_F)}{\#K_{4a-1}(\OO_F)}.
\end{equation}
Moreover, for every even $n\geq2$ and every prime $p$,
\begin{equation}\label{cohmainintro}
 \zeta_F(1-n)\sim_p\frac{\#H^1_{\rm et}(X_p,D_p(n))}{\#H^0_{\rm et}(X_p,D_p(n))}.
\end{equation}
In particular, the Birch--Tate formula holds for every totally real $F$:
\begin{equation}\label{BTintro}
 |\zeta_F(-1)|=\frac{\#K_2(\OO_F)}{w_2(F)}.
\end{equation}
\end{theorem}

\begin{theorem}[Wiles and the odd-primary comparison]\label{odd}
For an odd prime $p$ and an even integer $n\geq2$,
\begin{align}
 \zeta_F(1-n)&\sim_p \frac{\#H^2_p(n)}{\#H^1_p(n)},\label{Wiles}\\
 \#H^2_p(n)&=\#K_{2n-2}(\OO_F)\{p\},\qquad
 \#H^1_p(n)=\#K_{2n-1}(\OO_F)\{p\}.\label{oddcomp}
\end{align}
\end{theorem}
\begin{proof}
The special-value form of Wiles's main theorem gives \eqref{Wiles}, with the Euler factors at $p$ omitted. Each omitted factor $1-(N\mathfrak p)^{n-1}$ is a $p$-adic unit. See \cite[Theorem 1.6]{Wiles} and \cite[VI, Theorem 8.7]{Weibel}. The odd-primary Quillen--Lichtenbaum isomorphisms identify $H^2_p(n)$ and $H^1_p(n)$ with the $\Z_p$-completions of $K_{2n-2}(R_p)$ and $K_{2n-1}(R_p)$, respectively. See \cite[VI, Theorem 8.2, Exercise 8.3 and the proof of Theorem 8.8]{Weibel}. These $K$-groups have rank zero by Borel's rank formula, since $n$ is even and $F$ is totally real. Inverting $p$ preserves their $p$-primary subgroups by localization and Quillen's finite-field calculation (Lemma~\ref{loc}). This gives \eqref{oddcomp}.
\end{proof}

\begin{theorem}[Rognes--Weibel, \cite{RW}, Theorem 0.1]\label{RWratio}
For every even integer $n\geq2$,
\begin{equation}\label{RW}
 \frac{\#H^2_2(n)}{\#H^1_2(n)}
 =2^d\frac{\#K_{2n-2}(R_2)\{2\}}{\#K_{2n-1}(R_2)\{2\}}.
\end{equation}
\end{theorem}
\begin{proof}
By \cite[Theorem 0.6]{RW}, if $n\equiv2\pmod4$, the even group in \eqref{RW} has order $\#H^2_2(n)$ and the odd group has order $2^d\#H^1_2(n)$. If $n\equiv0\pmod4$, the odd group has order $\#H^1_2(n)$, and the even group is the kernel of the surjection $H^2_2(n)\to(\Z/2)^d$ given by the real restrictions. Its order is $2^{-d}\#H^2_2(n)$. In each case the quotient gives \eqref{RW}.
\end{proof}

\begin{lemma}\label{loc}
For all $j\geq2$, the map $K_j(\OO_F)\to K_j(R_p)$ induces an isomorphism on $p$-primary subgroups.
\end{lemma}
\begin{proof}
The algebraic $K$-theory localization sequence has the segment
\[
 \bigoplus_{\mathfrak p\mid p} K_j(k(\mathfrak p))\longrightarrow K_j(\OO_F)
 \longrightarrow K_j(R_p)\longrightarrow
 \bigoplus_{\mathfrak p\mid p} K_{j-1}(k(\mathfrak p)),
\]
where $k(\mathfrak p)=\OO_F/\mathfrak p$ has cardinality $q=p^f$. Quillen's calculation \cite{Quillen} gives $K_{2a}(\mathbb F_q)=0$ and $K_{2a-1}(\mathbb F_q)\simeq\Z/(q^a-1)$ for $a\geq1$. Both outer groups are finite of order prime to $p$ and the middle groups are finitely generated. Tensoring with $\Z_p$ is exact and kills the outer groups, so the two middle groups have isomorphic $p$-primary torsion.
\end{proof}
The groups $K_{2n-2}(\OO_F)$ and $K_{2n-1}(\OO_F)$ are finite for even $n\geq2$ by Quillen's finite generation and Borel's rank theorem. The rank is zero in positive even degree, and in degree $2n-1\equiv3\pmod4$ it equals the number of complex places, which is zero here. See \cite[VI, \S8]{Weibel} and \cite[Theorem 6.2]{RW}.

\subsection{The input at two}
Let $F_\infty$ denote the cyclotomic $\Z_2$-extension of $F$, namely the compositum with the union of the maximal real subfields of the cyclotomic fields $\Q(\mu_{2^j})$. Its Galois group $\Gamma=\Gal(F_\infty/F)$ is isomorphic to the additive group $\Z_2$. Choose a topological generator $\gamma$ (its integer powers form a dense subgroup). The completed group ring
\[
 \Lambda=\Z_2[[\Gamma]]\simeq\Z_2[[T]],\qquad T=\gamma-1
\]
is the Iwasawa algebra. Let $S$ consist of the real places of $F$ and all primes of $F$ above $2$. Let $M_\infty/F_\infty$ be the maximal abelian pro-$2$ extension unramified outside places over $S$. Put
\[
 X=\Gal(M_\infty/F_\infty).
\]
Conjugation gives $X$ its $\Lambda$-module structure. Allowing ramification at the real places gives the module used in \cite[Appendix A, p.~46]{RW} and \cite[\S4.1]{Kurihara}. It is finitely generated and torsion over $\Lambda$, with no nonzero finite $\Lambda$-submodule \cite[Appendix A, p.~46]{RW}, \cite{Iwasawa}.

For a finitely generated torsion $\Lambda$-module $N$, define its characteristic ideal by the product over the height-one primes $\mathfrak q$ of $\Lambda$
\[
 \cha_\Lambda(N)=\prod_{\operatorname{ht}\mathfrak q=1}
 \mathfrak q^{\operatorname{length}_{\Lambda_{\mathfrak q}}N_{\mathfrak q}}.
\]
For each height-one prime $\mathfrak q$, the localization $\Lambda_{\mathfrak q}$ is a discrete valuation ring and the exponent is its module length. Only finitely many exponents are nonzero. Since $\Lambda=\Z_2[[T]]$ is factorial, we can choose a generator $f(T)$ of $\cha_\Lambda(X)$.

Write $g$ for the Deligne--Ribet $2$-adic zeta pseudomeasure. It belongs to the fraction field of $\Lambda$ and satisfies $Tg\in\Lambda$. Because $F$ is totally real, the image of $\kappa_2$ contains $-1$ and is the product of $\{\pm1\}$ with an open subgroup of $1+4\Z_2$. Projection to the latter gives a character of $\Gamma$. Let $u\in1+4\Z_2$ be its value on $\gamma$. For even $n\geq2$ put $t_n=u^n-1\ne0$. Then
\begin{equation}\label{interp}
 g(t_n)=\zeta_F(1-n)\prod_{\mathfrak p\mid2}(1-(N\mathfrak p)^{n-1}),
\end{equation}
where $N\mathfrak p=\#k(\mathfrak p)$. This is the interpolation formula of \cite[\S4.1]{Kurihara} for the trivial character in even weights. Compare \cite[Appendix A, pp.~45--46]{RW} and \cite{DR}. All factors in the product are $2$-adic units. The values of $G(T)=Tg$ agree with those of Kolster's numerator at $T=t_n$. Since the values $t_{2^a}$ accumulate at zero, these specializations determine the power series.

Kurihara's Theorem 4.1 and the second remark following it \cite[\S4.1]{Kurihara} give the equality of characteristic ideals in $\Lambda$
\begin{equation}\label{char}
 \cha_\Lambda(X)=G(T)\Lambda.
\end{equation}
Here we take the identity extension $F/F$ in that theorem. The interpolation formula \eqref{interp} and the description of $X$ identify its two sides with the characteristic series and analytic numerator in Kolster's appendix. In particular no assumption on the Iwasawa $\mu$-invariant, the exponent of $2$ dividing the characteristic series, is required. Kolster's Theorem A.1 in \cite{RW} now gives directly
\begin{equation}\label{Kolster}
 \zeta_F(1-n)\sim_2\frac{\#H^2_2(n)}{\#H^1_2(n)}.
\end{equation}
The omitted Euler factors in \eqref{interp} are $2$-adic units. This is the only main-conjecture input required for the ordinary special-value theorem.
\begin{proof}[Proof of Theorem~\ref{main}]
Put $n=2a$. For every odd prime $p$, Theorem~\ref{odd} gives
\[
 v_p(\zeta_F(1-n))=v_p\left(\frac{\#K_{2n-2}(\OO_F)}{\#K_{2n-1}(\OO_F)}\right).
\]
For $p=2$, \eqref{Kolster}, Theorem \ref{RWratio} and Lemma \ref{loc} give
\[
 v_2(\zeta_F(1-n))=v_2\left(2^d\frac{\#K_{2n-2}(\OO_F)}{\#K_{2n-1}(\OO_F)}\right).
\]
These valuations determine the absolute value of the rational number $\zeta_F(1-n)$. In the functional equation the completed zeta value at $2a$ is positive, and the Euler gamma factor at $s=1-2a$ has sign $(-1)^a$ at each real embedding. Thus $\zeta_F(1-2a)$ has sign $(-1)^{ad}$, giving \eqref{Lintro}.

The rational cohomology $H^i_{\rm et}(X_p,\Q_p(n))$ vanishes for $i=0,1,2$. In degree zero this follows from the infinite cyclotomic image, and in degrees one and two it follows from the finiteness of $H^i_p(n)$. The coefficient sequence $0\to\Z_p(n)\to\Q_p(n)\to D_p(n)\to0$ thus gives
\[
 H^0_{\rm et}(X_p,D_p(n))\simeq H^1_p(n),
 \qquad H^1_{\rm et}(X_p,D_p(n))\simeq H^2_p(n).
\]
Together with \eqref{Wiles} and \eqref{Kolster}, this proves \eqref{cohmainintro}.

For $a=1$, the odd-primary comparison and \eqref{H1} show that the odd part of $\#K_3(\OO_F)$ equals the odd part of $w_2(F)$. At $2$, Theorem 0.6 of \cite{RW} in degree three gives $\#K_3(R_2)\{2\}=2^d\#H^1_2(2)$. By Lemma \ref{loc} and \eqref{H1}, this is $2^d$ times the $2$-primary part of $w_2(F)$. Thus
\[
 \#K_3(\OO_F)=2^d w_2(F),
\]
and the absolute value of the special-value formula at $a=1$ becomes \eqref{BTintro}.
\end{proof}

\begin{corollary}\label{weighted}
For every even $n=2m\geq2$ the following equivalent form of the result holds:
\[
 \zeta_F(1-n)=\frac{(-1)^{md}}{w_n(F)}
 \begin{cases}
 \#K_{2n-2}(\OO_F),& n\equiv2\pmod4,\\
 2^d\#K_{2n-2}(\OO_F),& n\equiv0\pmod4.
 \end{cases}
\]
\end{corollary}
\begin{proof}
Combine \eqref{oddcomp} and \eqref{H1} with the two cases of \cite[Theorem 0.6]{RW} used in the proof of Theorem~\ref{RWratio}. This gives $\#K_{2n-1}(\OO_F)=2^d w_n(F)$ if $n\equiv2\pmod4$ and $\#K_{2n-1}(\OO_F)=w_n(F)$ if $n\equiv0\pmod4$. Substitute in \eqref{Lintro}.
\end{proof}

\subsection{Lichtenbaum's original formulations}
In \cite[pp.~491--495]{Lichtenbaum73}, the Birch--Tate formula is Conjecture 2. In the discussion preceding Conjecture 2.5, Lichtenbaum specifies an odd prime and refers back to the notation of \S1. We record the consequences for those conjectures using the original variable $m=n-1$. Proposition~\ref{realvanishing} gives the higher-degree groups for ordinary \'etale cohomology at $2$.

\begin{corollary}\label{origconsequence}
The value identities of \cite[Conjectures 1.4 and 1.5]{Lichtenbaum73} hold at odd primes, and their ordinary \'etale analogues in degrees zero and one hold at $2$. For every positive odd $m$, Serre's integrality formula is refined by
\[
 w_{m+1}(F)|\zeta_F(-m)|=
 \begin{cases}
 \#K_{2m}(\OO_F),&m\equiv1\pmod4,\\
 2^d\#K_{2m}(\OO_F),&m\equiv3\pmod4
 \end{cases}.
\]
Conjecture 2.4 holds with the exact factor $2^d$ in \eqref{Lintro}.
\end{corollary}
\begin{proof}
Take $n=m+1$ in \eqref{cohmainintro}. The case $m=1$ gives the weight-two identity. Corollary~\ref{weighted} gives the formula for $w_{m+1}(F)|\zeta_F(-m)|$, and \eqref{Lintro} gives the exact factor at $2$ in Conjecture 2.4.
\end{proof}

\begin{proposition}\label{realvanishing}
Let $F$ be totally real of degree $d$ and $n\geq2$ even. For ordinary \'etale cohomology,
\[
 H^q(X_2,D_2(n))\simeq
 \begin{cases}
 (\Z/2)^d,&q\geq3\text{ odd},\\
 0,&q\geq2\text{ even}.
 \end{cases}
\]
For odd $p$ the corresponding groups vanish for all $q\geq2$.
\end{proposition}
\begin{proof}
The degree-two assertion at $2$ is \cite[Proposition 4.6]{RW}, and the assertion for odd $p$ follows from the odd-primary analogue (see \cite[Theorems 4.2, 4.5 and the remark after Proposition 4.7]{RW}). For $q\geq3$ the restriction to real places is an isomorphism by Tate's theorem \cite[Theorem 4.2]{RW}. At each real place the absolute Galois group is cyclic of order two and acts trivially on $D_2(n)$, since $n$ is even. Its periodic resolution computes odd-degree cohomology as $D_2(n)[2]\simeq\Z/2$ and positive even-degree cohomology as $D_2(n)/2D_2(n)=0$. At odd $p$ the order two of the real Galois group is invertible on the coefficients, so its positive-degree cohomology vanishes.
\end{proof}
Thus the higher-degree assertion holds at odd primes. The analogous vanishing with ordinary $2$-primary coefficients fails already for $H^3(\Spec\Z[1/2],D_2(2))$.

\section{Regulators and leading terms}\label{regulators}
Let $F$ be a number field with $r_1$ real embeddings and $r_2$ pairs of complex embeddings. For $n\ge2$ write $d_n=\operatorname{rank}K_{2n-1}(\OO_F)$. Borel's rank theorem gives $d_n=r_2$ for even $n$ and $d_n=r_1+r_2$ for odd $n$. By the functional equation, $d_n$ is also the order of vanishing at $1-n$. Write $\zeta_F^*(1-n)$ for the coefficient of $(s+n-1)^{d_n}$ in the Taylor expansion of $\zeta_F(s)$.

\subsection{The spherical regulator}
Write $SU$ and $SO$ for the stable special unitary and special orthogonal groups. In Definition 9.10 of \cite{Burgos}, the spherical regulator $R_n^{\rm Lich}(F)$ is the covolume of the image of the free part of $K_{2n-1}(\OO_F)$ in real primitive homology, measured using the Hurewicz images of the homotopy groups of $SU$ and $SU/SO$. The covolume in rank zero is one. Question 4.2 of \cite{Lichtenbaum73} asks when one has
\begin{equation}\label{origreg}
 |\zeta_F^*(1-n)|=\frac{\#K_{2n-2}(\OO_F)}{\#K_{2n-1}(\OO_F)_{\rm tors}}R_n^{\rm Lich}(F).
\end{equation}

\begin{proposition}
With the original spherical normalization of Definition 9.10 in \cite{Burgos}, \eqref{origreg} fails for every number field and every $n\ge2$.
\end{proposition}
\begin{proof}
Borel's theorem in this normalization, as stated in \cite[Theorem 9.12]{Burgos}, says that $|\zeta_F^*(1-n)|/(\pi^{d_n}R_n^{\rm Lich}(F))$ is nonzero rational. For $d_n>0$, \eqref{origreg} would contradict the transcendence of $\pi$. In rank zero, $F$ is totally real and $n$ is even, so Theorem~\ref{main} gives a discrepancy by the factor $2^{[F:\Q]}$.
\end{proof}

Lichtenbaum allowed for a different normalization in Question 4.2. His later formulation uses the cohomology of a weight complex \cite[\S8]{Lichtenbaum84}.

\subsection{The motivic regulator}
Put $X=\Spec\OO_F$ and let $\Z(n)$ be the weight-$n$ motivic complex on the \'etale site, given by Bloch's cycle complex in cohomological degrees. Write $M^i_n=\mathbb H^i_{\rm et}(X,\Z(n))$ for its hypercohomology and let $h_n(F)=\#M^2_n$. The group $M^1_n$ is finitely generated with torsion of order $w_n(F)$, and $M^2_n$ is finite. See \cite[\S5.8.3]{FlachMorin}.

For an integer $j$ put
\[
 B_j(F)=\prod_{v\mid\infty}\bigl((2\pi i)^j\Z\bigr)^{G_{F_v}},
 \qquad V_j(F)=B_j(F)\otimes_{\Z}\mathbb R.
\]
The product runs over archimedean places, one for each conjugate pair of complex embeddings. At a real place the involution is complex conjugation, and at a complex place the group is trivial. The Beilinson regulator $r_n^M$ takes $M^1_n$ to $V_{n-1}(F)$ via the identification of degree-one real Deligne cohomology with the archimedean coordinates. This identification uses the decomposition of $\mathbb C$ into the real lines $(2\pi i)^n\mathbb R$ and $(2\pi i)^{n-1}\mathbb R$. Denote by $R_n^M(F)$ the covolume of the image of $M^1_n/(M^1_n)_{\rm tors}$, with $B_{n-1}(F)$ of covolume one. Equivalently, the pairing
\[
 V_{n-1}(F)\times V_{1-n}(F)\longrightarrow\mathbb R,
 \qquad (\alpha,\beta)\longmapsto\sum_{v\mid\infty}\alpha_v\beta_v
\]
identifies the normalizing lattice with $\operatorname{Hom}_{\Z}(B_{1-n}(F),\Z)$. The generators $(2\pi i)^{n-1}$ and $(2\pi i)^{1-n}$ multiply to one in each nonzero coordinate.

With this normalization the number-ring conjecture of Flach--Morin \cite[\S5.8.3, (88)]{FlachMorin} takes the form
\begin{equation}\label{motconj}
 |\zeta_F^*(1-n)|=\frac{h_n(F)}{w_n(F)}R_n^M(F).
\end{equation}
This holds for fields abelian over $\Q$ by \cite[Proposition 5.35]{FlachMorin}. See also \cite[Definition 6.5, Proposition 6.7 and Lemma 7.1]{Beshenov} for the formulation using the shifted cycle complex. The positive-rank formula for general number fields remains conjectural.

\subsection{The regulator on algebraic \texorpdfstring{$K$}{K}-groups}
Write $\mathbb R(j)=(2\pi i)^j\mathbb R$ and let $\sigma$ range over the embeddings $F\hookrightarrow\mathbb C$, with $\bar\sigma$ the conjugate embedding. Put
\[
 V_{n-1}^+=\{(c_\sigma)\in\textstyle\bigoplus_\sigma\mathbb R(n-1):c_{\bar\sigma}=\overline{c_\sigma}\}.
\]
Following \cite[\S2.1.1]{BDJGRY}, compose each embedding-induced map $K_{2n-1}(\OO_F)\to K_{2n-1}(\mathbb C)$ with the Beilinson regulator $\operatorname{reg}_n:K_{2n-1}(\mathbb C)\to\mathbb R(n-1)$. The resulting map $\operatorname{reg}_{n,F}:K_{2n-1}(\OO_F)\to V_{n-1}^+$ has torsion kernel and full lattice image by Borel's theorem. Let $R_n^K(F)$ be the covolume of the image with respect to the lattice
\[
 W_{n-1}^+
 =\{(c_\sigma)\in\textstyle\bigoplus_\sigma(2\pi i)^{n-1}\Z
        :c_{\bar\sigma}=\overline{c_\sigma}\}.
\]
The renormalized Borel regulator has covolume $2^{d_n}R_n^K(F)$ in the convention of \cite[Remark 2.5(i)]{BDJGRY}.

Let $c^S$ and $c^{DF}$ denote respectively the Soul\'e and Dwyer--Friedlander Chern class homomorphisms from $K_{2n-1}(\OO_F)\otimes\Z_2$ to $H^1_{\rm et}(\OO_F[1/2],\Z_2(n))$. They become isomorphisms over $\Q_2$. Define
\[
 t_n^2(F)=v_2\bigl(\det((c^S\otimes\Q_2)(c^{DF}\otimes\Q_2)^{-1})\bigr),
 \quad t_n^1=\begin{cases}-1&n\equiv1\pmod4,\\-2&n\equiv3\pmod4,\\1&n\text{ even}.\end{cases}
\]
By \cite[Theorem 2.3]{BDJGRY}, the Bloch--Kato Tamagawa number conjecture for the Tate motive of $F$ in weight $1-n$ is equivalent to
\begin{equation}\label{precisek}
 \frac{|\zeta_F^*(1-n)|}{R_n^K(F)}
 =2^{r_2+r_1t_n^1+t_n^2(F)}
 \frac{\#K_{2n-2}(\OO_F)}{\#K_{2n-1}(\OO_F)_{\rm tors}}.
\end{equation}
Here the Tate motive is the permutation motive of the embeddings of $F$ with twist $1-n$. The exponent $t_n^2(F)$ measures the change between the two Chern class maps on the free lattice. It vanishes in weight two by Levine's theorem \cite[Remark 2.5(ii)]{BDJGRY}. In rank zero the determinant and regulator are both one, and \eqref{precisek} is the absolute-value form of \eqref{Lintro}. The equality \eqref{precisek} holds for fields abelian over $\Q$ by \cite[Corollary 2.6]{BDJGRY}.

\section{The Coates--Sinnott conjecture}\label{cssec}
\subsection{The general Fitting ideal formula}
Keep the notation $E/F$, $G$ and $S$ of Section~\ref{introcs}. For a character $\chi:G\to\mathbb C^\times$ write $e_\chi=|G|^{-1}\sum_{g\in G}\chi(g)g^{-1}$. Thus the group-ring-valued function
\[
 \Theta_S(z)=\sum_\chi L_S(z,\chi^{-1})e_\chi
\]
has the value $\Theta_S(1-n)$ introduced there. We write $\Theta_{E/F,S}(z)$ when the extension is to be specified. For any prime $p$ put $R_p=\Z_p[G]$ and
\[
 M_{n,p}(E)=H^2_{\rm et}(\OO_{E,S}[1/p],\Z_p(n)).
\]
This is a finite module for $n\ge2$. The coefficient sequence identifies $W_{n,p}(E)$ with the torsion in $H^1_{\rm et}(\OO_{E,S}[1/p],\Z_p(n))$, as the rational degree-zero group vanishes. The notation $e_n$, $s=s(E/F)$, $t=t(E/F)$ and $a_n=a_n(E/F)$ is as in Section~\ref{introcs}.

\begin{theorem}\label{cscohgeneral}
For every finite abelian extension $E/F$ of number fields, every integer $n\ge2$ and every prime $p$, we have
\begin{equation}\label{csgeneralformula}
 \operatorname{Ann}_{R_p}W_{n,p}(E)\,\Theta_S(1-n)
 =2^s e_n\operatorname{Fitt}^0_{R_p}M_{n,p}(E).
\end{equation}
\end{theorem}

\begin{theorem}\label{csintegral}
For every finite abelian extension $E/F$ of number fields and every integer $n\ge2$, we have
\begin{equation}\label{csformula}
 \operatorname{Ann}_{\Z[G]}W_n(E)\,\Theta_S(1-n)
 =2^{a_n}e_n\operatorname{Fitt}^0_{\Z[G]}K_{2n-2}(\OO_{E,S}).
\end{equation}
Both sides are ideals of $\Z[G]$. In particular, if $E/F$ is an extension of totally real fields and $n$ is even, the factor $2^{a_n}e_n$ is $1$ for $n\equiv2\pmod4$ and $2^{[F:\Q]}$ for $n\equiv0\pmod4$.
\end{theorem}

The functional equation gives $\Theta_S(1-n)=0$ if $F$ has a complex place, and, for $F$ totally real, its value on a character is zero unless $\chi(c_v)=(-1)^n$ at every real place $v$. Thus both equalities are immediate when $e_n=0$. In the other cases every character on which $e_n$ is nonzero has a nonzero value at $1-n$, since the functional equation relates it to an Euler product at $n>1$. At odd primes the two equalities follow from \cite[Corollary 12.6]{JN} and the Quillen--Lichtenbaum comparison, since the powers of $2$ are units. We will prove the equality at $2$ by specializing the arithmetic complex over a totally real field and then computing the effect of corestriction from $E$.

\subsection{Corestriction and the real places}
For a finite set $S$ containing the infinite and dyadic places of a number field $P$, and a finite free $\Z_2$-module $T$ with continuous $G_S(P)$-action, write
\[
 H_S^j(P,T)=H^j(G_S(P),T),\qquad D_T=T\otimes_{\Z_2}(\Q_2/\Z_2).
\]
We use continuous cohomology, taking the inverse limit of the cohomology with coefficients $T/2^bT$ for the lattice $T$. Finiteness of cohomology with finite coefficients gives the Mittag--Leffler property needed for exactness of these limits. With $2$ inverted, the Galois cohomology of such coefficients agrees with their \'etale cohomology on the ring of $S$-integers, by \cite[Theorem A.1.1]{ConradMasullo}. At a real place $w$ we write $H^j(P_w,T)$ for the cohomology of the group of order two. We need the following form of descent.

\begin{lemma}\label{cscorestriction}
Let $L/P$ be a finite abelian extension with group $H$. Suppose that $S$ also contains all the finite places ramified in $L$, and that every real decomposition group of $P$ acts trivially on $T$. Let $\Sigma$ be the real places of $P$ becoming complex in $L$. Corestriction gives an exact sequence
\begin{equation}\label{cscorres}
 0\longrightarrow H_S^2(L,T)_H\xrightarrow{\operatorname{cor}}H_S^2(P,T)
 \xrightarrow{\mathrm{res}_\Sigma}\bigoplus_{w\in\Sigma}H^2(P_w,T)\longrightarrow0.
\end{equation}
Here the subscript $H$ denotes coinvariants, the quotient by all differences $hx-x$, with the action on cohomology induced by conjugation and the action on the coefficients. The sequence commutes with automorphisms of $L/P$ and with the action of a larger Galois group over which the coefficient action is defined and $\Sigma$ is stable.
\end{lemma}
\begin{proof}
Let $U_0=\Z_2[H]\otimes_{\Z_2}T$, with the diagonal action of $G_S(P)$, where the first factor has the regular action through $H$. This is the induced module for $T|_{G_S(L)}$. Denote the kernel of its augmentation $U_0\to T$ by $I$. Choose generators $h_1,\ldots,h_m$ of $H$ and let $U_1=U_0^{\oplus m}$. Right multiplication by $h_j-1$ in the $j$th summand gives a surjection $U_1\to I$, since these elements generate the augmentation ideal. Let $J$ be its kernel. Both sequences
\[
 0\to I\to U_0\to T\to0,\qquad 0\to J\to U_1\to I\to0
\]
are exact sequences of lattices. All their terms are finite free over $\Z_2$. Shapiro's lemma identifies $H_S^2(P,U_0)$ with $H_S^2(L,T)$ and the map to $H_S^2(P,T)$ with corestriction. Under this identification the map induced by the $j$th multiplication operator is $h_j-1$ or $h_j^{-1}-1$, according to the convention for Shapiro's isomorphism; both generate the same subgroup of differences.

For any of these lattices $V$, the higher-degree restriction theorem gives an isomorphism
\[
 H_S^q(P,V)\xrightarrow{\sim}\bigoplus_{w\text{ real}}H^q(P_w,V)\qquad(q\ge3).
\]
This is Tate's theorem for the finite coefficients $V/2^bV$ (\cite[Theorem 1.2.1]{ConradMasullo}); the lattice assertion follows by inverse limits. In positive degrees ordinary and Tate cohomology at a real place agree.

We first show that $H_S^2(P,U_1)\to H_S^2(P,I)$ is surjective. At a place becoming complex, the restrictions of $U_0$ and $U_1$ to the real group are sums of induced modules from the trivial subgroup, so their positive-degree cohomology is zero. As $H^1(P_w,T)=0$ by triviality of the real action and torsion-freeness, the first sequence gives $H^2(P_w,I)=0$. At a place remaining real all the modules have trivial action and $H^2(P_w,V)=V/2V$. There the map $H^2(P_w,U_1)\to H^2(P_w,I)$ is surjective as well. By the second sequence the map $H^3(P_w,J)\to H^3(P_w,U_1)$ is injective at every real place. The higher-degree restriction theorem gives the corresponding global injection, proving the required global surjection. The first sequence now identifies the kernel of corestriction with the image of $H_S^2(P,I)$, which is the sum of the subgroups $(h_j-1)H_S^2(L,T)$. This proves injectivity on coinvariants.

The obstruction to lifting a class of $H_S^2(P,T)$ to $H_S^2(P,U_0)$ lies in $H_S^3(P,I)$ and can therefore be tested at the real places. Where the place remains real the augmentation splits as a map of modules for the real group, so the obstruction is zero. Where it becomes complex the local connecting map $H^2(P_w,T)\to H^3(P_w,I)$ is injective because $H^2(P_w,U_0)=0$. Thus the image of corestriction is the kernel of the restriction in \eqref{cscorres}.

It remains to prove surjectivity of that restriction. For $V=T/2^bT$, let $V^D=\operatorname{Hom}(V,\mu_{2^b})$ with its natural Galois action. The last terms of Poitou--Tate duality are
\[
 H_S^2(P,V)\longrightarrow\bigoplus_{w\in S}H^2(P_w,V)
 \longrightarrow H_S^0(P,V^D)^\vee\longrightarrow0,
\]
where $(-)^\vee=\operatorname{Hom}(-,\Q_2/\Z_2)$ on finite abelian groups (\cite[Theorem 1.2.3]{ConradMasullo}). Restriction on $H^0(P,V^D)$ to a fixed dyadic completion is injective. By local duality the corresponding dyadic summand in the middle surjects onto the last term. We can therefore supplement any prescribed real classes by a dyadic class to lift them to global cohomology. Projection onto the selected real summands is surjective for every $b$, and remains so in the inverse limit, since the groups at finite levels are finite. This gives \eqref{cscorres}. All the maps in that sequence are the natural restriction and corestriction maps; the kernel description does not depend on the chosen generators. This proves the equivariance assertion.
\end{proof}

\begin{lemma}\label{csfitextension}
Let $A$ be a commutative Noetherian ring in which $2$ is a non-zero-divisor. If $0\to U\to V\to(A/2A)^s\to0$ is exact with finitely presented terms, then
\[
 \operatorname{Fitt}^0_A(V)=2^s\operatorname{Fitt}^0_A(U).
\]
\end{lemma}
\begin{proof}
Choose a presentation matrix $D$ for $U$ and lift the standard generators of the quotient to $V$. Relations among these generators reduce in the quotient to combinations of the standard relations $2e_j$. Lifting these relations and adjoining the relations of $U$ gives a presentation of $V$ with matrix
\[
 \begin{pmatrix}D&C\\0&2I_s\end{pmatrix},
\]
where $I_s$ is the identity matrix and $C$ records the lifted relations. A maximal minor of the size of the number of rows is zero unless it contains all the last $s$ columns. Each remaining minor is, up to sign, $2^s$ times a minor of $D$ of the size of the number of its rows. This gives the asserted equality, including the case $s=0$.
\end{proof}

\subsection{Specialization of the arithmetic complex}
We will use the determinant argument for two coefficient lattices over a totally real field. Let $P/F$ be a finite abelian extension of totally real fields, let $B_0=\Z_2[\Gal(P/F)]$, and enlarge $S$ to contain the dyadic places. Fix $n\ge2$. For even $n$ let $\eta$ be the trivial character of $G_F$; for odd $n$ let $\eta:G_F\to\{1,-1\}$ be the character of the action on $\mu_4$. Thus for odd $n$ its kernel fixes $F(\sqrt{-1})$. Define $T=\Z_2(n)\otimes\Z_2(\eta)$, where $\Z_2(\eta)$ is the rank-one lattice on which $G_F$ acts through $\eta$. The character of $T$ is $\rho=\kappa_2^n\eta$. In either case the real decomposition groups act trivially. Write $D=D_T$, $W_T=H^0(P,D)$ and $A_T=H_S^1(P,D)$. The finite group $W_T$ is cyclic: it is a subgroup of the underlying group $\Q_2/\Z_2$ of $D$, and the cyclotomic image on the tower is infinite.

We have
\begin{equation}\label{cscoeff}
 H_S^1(P,T\otimes_{\Z_2}\Q_2)=H_S^2(P,T\otimes_{\Z_2}\Q_2)=0,
 \qquad A_T\simeq H_S^2(P,T).
\end{equation}
For even $n$ the vanishings follow from the rank and finiteness assertions of \cite[Proposition 6.12]{RW}, since $P$ is totally real. For odd $n$, restriction to $P(\sqrt{-1})$ and averaging over its group of order two identify rational cohomology with the $\eta$-eigenspaces of the untwisted rational cohomology there. In degree one the whole group and its invariant part have the same dimension $[P:\Q]$, by the rank formula in \cite[Proposition 6.12]{RW}; the nontrivial eigenspace is therefore zero. In degree two the whole group is zero by the same proposition. These statements remain true after inverting the additional primes of $S$: the residue terms in the relevant degrees are zero with rational coefficients, since their Frobenius eigenvalues are nontrivial powers of their residue field cardinalities, possibly multiplied by $\eta(\sigma_v)$. The lattice cohomology groups are compact, and reduction modulo $2$ injects their quotient by $2$ into the corresponding finite-coefficient cohomology. Hence they are finitely generated over $\Z_2$ by the compact form of Nakayama's lemma. The rational vanishing just proved gives finiteness in degrees one and two. The coefficient sequence for $T$ now gives the isomorphism in \eqref{cscoeff}, so $A_T$ is finite.

For a bounded complex $C$ of finite projective modules over a commutative ring $B$, write $\Det_B(C)$ for the alternating tensor product of the determinant lines of its terms. The determinant line of a projective module is its top exterior power on each constant-rank factor. When $C$ is acyclic over the total quotient ring (the ring obtained by inverting all non-zero-divisors), the acyclic determinant trivialization identifies this line with a fractional ideal. For group rings the notation $x^\#$ means the involution induced by $g\mapsto g^{-1}$; it is used also for ideals. Write $U^\vee=\operatorname{Hom}_{\rm cont}(U,\Q_2/\Z_2)$ for the dual of a compact or finite module, with contragredient action $(gf)(u)=f(g^{-1}u)$.

Let $P_\infty$ be the cyclotomic $\Z_2$-extension of $P$, put $\mathcal G=\Gal(P_\infty/F)$, $\Gamma=\Gal(P_\infty/P)$ and $B=\Z_2[[\mathcal G]]$. Let $X_S$ be the Galois group of the maximal abelian pro-$2$ extension of $P_\infty$ unramified outside $S$, allowing ramification at the real places. In the convention of \cite[\S4.1]{Kurihara}, the complex $C_\infty=R\Gamma_c(\OO_{P_\infty,S},\Z_2(1))$ of cohomology with compact support in the tower has cohomology $X_S$ in degree two, the trivial module $\Z_2$ in degree three, and zero in other degrees. By \cite[Theorem 4.1 and proof of Corollary 4.3]{Kurihara} it is represented by finite projective $B$-modules in degrees $1,2,3$, and
\[
 \Det_B(C_\infty)^{-1}=g_SB,
\]
where $g_S$ is the Deligne--Ribet pseudomeasure, which belongs to the total quotient ring and has the property that its product with the augmentation ideal of $B$ lies in $B$.

The character $\rho$ factors through $\mathcal G$. Indeed, on the sign subgroup of the cyclotomic character it is trivial, so it factors through the real cyclotomic tower. The map
\[
 \varphi:B\longrightarrow B_0,\qquad \sigma\longmapsto\rho(\sigma)\bar\sigma
\]
uses restriction $\bar\sigma$ to $P$. Let $\gamma$ generate $\Gamma$ topologically and put $a=\rho(\gamma)$. Its value is not $1$, since the cyclotomic character has infinite image on $\Gamma$ and $\eta$ is finite. Twisting the ordinary quotient map by $\rho$ shows that $\varphi$ is surjective with kernel $(\gamma-a)$; this element is regular, since $B$ is finite free over $\Z_2[[\Gamma]]$. Set $C_\rho=B_0\otimes^{\mathbf L}_{B,\varphi}C_\infty$, where the superscript denotes derived tensor product. The two-term free resolution of $B_0$ gives
\[
 0\to H^j(C_\infty)/(\gamma-a)\to H^j(C_\rho)
 \to H^{j+1}(C_\infty)[\gamma-a]\to0.
\]
The brackets here mean the kernel of multiplication. On the trivial $\Z_2$-module multiplication by $\gamma-a$ is injective. The resulting cohomology in degrees two and three is respectively $(X_S\otimes\Z_2(\rho^{-1}))_\Gamma$ and $(\Z_2(\rho^{-1}))_\Gamma$. The twist notation means tensoring with the rank-one lattice with the specified character. Since $D$ is trivial over $P_\infty$, Hochschild--Serre and the equalities $H^1(\Gamma,D)=D/(a-1)D=0=H^2(\Gamma,D)$ give
\[
 H_S^1(P,D)\simeq\operatorname{Hom}_{\rm cont}(X_S,D)^\Gamma.
\]
Dualizing identifies $H^2(C_\rho)=A_T^\vee$ and $H^3(C_\rho)=W_T^\vee$, with their indicated $B_0$-actions. The alternating sum of the $\Z_2[[\Gamma]]$-ranks of the projective terms is zero because the original complex is torsion. Specialization carries these ranks to the $\Z_2$-ranks of the specialized terms. Since $H^2(C_\rho)$ and $H^3(C_\rho)$ are finite, $H^1(C_\rho)$ has rank zero. It is a submodule of the first projective term, hence is torsion-free over $\Z_2$ and vanishes.

For characters $\chi$ of $\Gal(P/F)$ define $\Theta^\eta\in\Q_2[\Gal(P/F)]$ by its character values $\chi(\Theta^\eta)=L_S(1-n,\eta\chi^{-1})$. This is a rational group-ring element: in the odd case it is the image, under the sign-twisted quotient, of the equivariant value for $P(\sqrt{-1})/F$. Kurihara's interpolation convention is $(\kappa_2^n\psi)(g)=L_S(1-n,\psi)$ on the tower obtained by adjoining $\mu_4$ to $P_\infty$, with $g_S$ the image of $g$ in $B$ (\cite[\S4.1, (11)]{Kurihara}). Taking $\psi=\eta\chi$ shows that $\varphi(g_S)=(\Theta^\eta)^\#$. The specialization is defined because $(\gamma-1)g_S\in B$ and $\varphi(\gamma-1)=a-1\ne0$. To see compatibility with the determinant trivialization, localize at the inverse image of the zero prime of each field factor of $\Q_2[\Gal(P/F)]$. The reduction of the specialized projective complex to its residue field is acyclic by the finiteness just proved. Over the local ring the complex is consequently contractible, by successively splitting off invertible entries of the differentials. The acyclic determinant trivialization then specializes on each factor. We obtain
\begin{equation}\label{csdet}
 \Det_{B_0}(C_\rho)^{-1}=(\Theta^\eta)^\#B_0.
\end{equation}
All the characters $\eta\chi$ have the parity required by $n$, so these special values are nonzero. In particular the right side is an invertible fractional ideal.

\subsection{From determinants to Fitting ideals}
\begin{lemma}\label{csfittlemma}
Let $R=\Z_p[G]$ for any prime $p$ and finite abelian $G$. Write $M^\vee$ for the contragredient dual of a finite $R$-module $M$ with values in $\Q_p/\Z_p$. Let $C$ be a complex of finitely generated projective $R$-modules in degrees $1,2,3$, with $H^1(C)=0$ and finite $M=H^2(C)$, $N=H^3(C)$. If $\lambda\in\Q_p[G]^\times$ generates $\Det_R(C)^{-1}$, then
\[
 \operatorname{Fitt}^0_R(M^\vee)=\lambda^\#\operatorname{Fitt}^0_R(N)^\#.
\]
If $N$ is cyclic, the right side is $\lambda^\#\operatorname{Ann}_R(N^\vee)$.
\end{lemma}
\begin{proof}
Write the differentials as $Q^1\xrightarrow{d^1}Q^2\xrightarrow{d^2}Q^3$. Take $h=p^b$ annihilating $N$. Projectivity of $Q^3$ gives a lift $f:Q^3\to Q^2$ with $d^2f=h$. To see that $(d^1,f):Q^1\oplus Q^3\to Q^2$ is injective, apply $d^2$ to a relation. Torsion-freeness forces the $Q^3$ coordinate to vanish. Then $H^1(C)=0$ forces the $Q^1$ coordinate to vanish. Its cokernel $B$ is finite by rational acyclicity. Put $B'=Q^3/hQ^3$. The two modules have projective resolutions of length at most one, and there is an exact sequence
\[
 0\longrightarrow M\longrightarrow B\longrightarrow B'\longrightarrow N\longrightarrow0.
\]
The map in the middle is induced by $d^2$. Its kernel and cokernel give the displayed sequence directly. Local bases for the projective terms show that $\operatorname{Fitt}^0_R(B)\operatorname{Fitt}^0_R(B')^{-1}=\lambda R$. Over the rational group ring, $f/h$ splits $d^2$, and replacing $f/h$ by $f$ scales the determinant by the determinant of multiplication by $h$ on $Q^3$. The latter generates the Fitting ideal of $B'$. Both ideals are invertible, by their square projective presentations. Johnston--Nickel \cite[Lemma 12.1]{JN}, which explicitly applies to every prime, gives
\[
 \operatorname{Fitt}^0_R(M^\vee)^\#\operatorname{Fitt}^0_R(B')
 =\operatorname{Fitt}^0_R(B)\operatorname{Fitt}^0_R(N).
\]
Cancel the invertible ideal and apply $\#$. For cyclic $N$, its zeroth Fitting ideal is its annihilator, and $\operatorname{Ann}_R(N)^\#=\operatorname{Ann}_R(N^\vee)$ by the definition of the dual action.
\end{proof}
Applying Lemma~\ref{csfittlemma} to $C_\rho$ and using \eqref{cscoeff} and \eqref{csdet}, we obtain
\begin{equation}\label{cs2coh}
 \operatorname{Ann}_{B_0}W_T\,\Theta^\eta=\operatorname{Fitt}^0_{B_0}H_S^2(P,T).
\end{equation}
This equality includes the ordinary even-weight formula over totally real fields (when $\eta=1$) as well as the twisted formula needed for descent in odd weights.

\subsection{Proof of the cohomological equality}
\begin{proof}[Proof of Theorem~\ref{cscohgeneral}]
The odd-primary assertion and the cases of vanishing were dealt with above. Suppose $p=2$, $F$ is totally real and $e_n\ne0$. Enlarge $S$ to contain the dyadic places. We first suppose, in odd weights, that $\sqrt{-1}\in E$. No such assumption is made in even weights.

Let $H$ be the subgroup of $G$ generated by the $c_v$, and put $P=E^H$. This is a totally real field, because every real embedding of $F$ extends only to real embeddings of $P$. Let $\eta$ be the character used in the specialization above. It factors through $G$ in the cases now under consideration. Its restriction to $H$ is the character $\varepsilon$ specified by $\varepsilon(c_v)=(-1)^n$; this assignment is consistent because $e_n\ne0$. In particular
\[
 e_n=|H|^{-1}\sum_{h\in H}\varepsilon(h)h.
\]
Use the quotient homomorphism
\[
 q_\eta:R_2\longrightarrow B_0=\Z_2[G/H],\qquad
 g\longmapsto\eta(g)\bar g.
\]
Its kernel is generated by $h-\varepsilon(h)$ for $h\in H$, as follows by twisting the ordinary quotient map by $\eta$. It thus identifies the integral quotient by these relations with $B_0$. After tensoring with $\Q_2$, it restricts to an isomorphism on $e_n\Q_2[G]$ and is zero on the complementary summand. For each $B_0$-module we use the corresponding $R_2$-action through $q_\eta$ when comparing the two rings.

With $T=\Z_2(n)\otimes\Z_2(\eta)$ and $D=D_T$, the restriction of $T$ to $G_E$ is the ordinary Tate twist, since $\eta$ is trivial on $G_E$. The action of $G$ on $H^0(E,D)$ and $H_S^2(E,T)$ is the ordinary action on the corresponding untwisted groups multiplied by $\eta$. The subgroup $H$ acts trivially on $H^0(E,D)$: each of its generators is represented by a complex conjugation in $G_F$, and such a conjugation acts trivially on $D$ by the definition of $T$. Hence $H^0(E,D)=H^0(P,D)=W_T$. It follows that the $R_2$-action on the original $W_{n,2}(E)$ factors through $q_\eta$, with the resulting $B_0$-action equal to the action on $W_T$. In particular
\begin{equation}\label{csannq}
 q_\eta\bigl(\operatorname{Ann}_{R_2}W_{n,2}(E)\bigr)=\operatorname{Ann}_{B_0}W_T.
\end{equation}
Evaluating on each character of $G/H$ gives $q_\eta(\Theta_S(1-n))=\Theta^\eta$.

Put $M=M_{n,2}(E)$. The coinvariants of $H_S^2(E,T)$ under $H$, with their $B_0$-action, identify with $B_0\otimes_{R_2,q_\eta}M$. Indeed the quotient imposes the relations $\eta(h)h x=x$, and the remaining action of $\bar g$ is $\eta(g)g$. Applying Lemma~\ref{cscorestriction} to $E/P$ gives an exact sequence of $B_0$-modules
\begin{equation}\label{csparitysequence}
 0\longrightarrow B_0\otimes_{R_2,q_\eta}M
 \xrightarrow{\operatorname{cor}} H_S^2(P,T)
 \longrightarrow (B_0/2B_0)^s\longrightarrow0.
\end{equation}
To identify the final term, note that each real place of $F$ splits completely in the totally real extension $P/F$. If it becomes complex in $E$, every place above it in $P$ becomes complex in $E/P$, and these places form one free orbit under $G/H$. Their local groups are copies of $T/2T\simeq\Z/2$. Since a rank-one lattice over $\Z_2$ has trivial action modulo $2$, the resulting module is one copy of $B_0/2B_0$ for each of the $s$ real places. No restriction on the number of distinct complex conjugations is needed for this description.

Combining \eqref{cs2coh}, \eqref{csannq}, Lemma~\ref{csfitextension} and the base-change property of Fitting ideals gives
\[
 \begin{aligned}
 q_\eta\bigl(\operatorname{Ann}_{R_2}W_{n,2}(E)\Theta_S(1-n)\bigr)
 &=\operatorname{Fitt}^0_{B_0}H_S^2(P,T)\\
 &=2^s\operatorname{Fitt}^0_{B_0}(B_0\otimes_{R_2,q_\eta}M)\\
 &=2^s q_\eta\bigl(\operatorname{Fitt}^0_{R_2}M\bigr).
 \end{aligned}
\]
Both sides of \eqref{csgeneralformula} are supported in the rational summand $e_n\Q_2[G]$. The restriction of $q_\eta$ to this summand is an isomorphism. The displayed equality therefore gives \eqref{csgeneralformula} itself.

Suppose now that $n$ is odd and $\sqrt{-1}\notin E$. Since $e_n\ne0$, $E$ is totally imaginary. Set $E'=E(\sqrt{-1})$, $G'=\Gal(E'/F)$, $H'=\Gal(E'/E)$ and let $q:\Z_2[G']\to\Z_2[G]$ be the ordinary quotient map. The extension $E'/E$ is unramified outside the dyadic places and has no real places in its base. By Lemma~\ref{cscorestriction}, with $P=E$, $L=E'$ and $T=\Z_2(n)$, corestriction identifies $M_{n,2}(E')_{H'}$ with $M_{n,2}(E)$. Fitting ideals thus commute with this descent. Also
\[
 W_{n,2}(E)^\vee=(W_{n,2}(E')^\vee)_{H'}.
\]
Both dual modules are cyclic, so their zeroth Fitting ideals are their annihilators. The base-change property and the involution $\#$ give
\[
 q\bigl(\operatorname{Ann}_{\Z_2[G']}W_{n,2}(E')\bigr)
 =\operatorname{Ann}_{R_2}W_{n,2}(E).
\]
Artin formalism maps the special value for $E'/F$ to that for $E/F$. The same quotient maps its parity idempotent to $e_n$ by the defining product of the real-place factors. The number of real places becoming complex is unchanged, since $E$ is already totally imaginary. Applying $q$ to the equality for $E'/F$ proves it for $E/F$.

Finally, adjoining dyadic places to $S$ multiplies $\Theta_S(1-n)$ by Euler factors $1-(Nv)^{n-1}\sigma_v^{-1}$ in $1+2R_2\subset R_2^\times$. The cohomology on the right in \eqref{csgeneralformula} already has $2$ inverted and does not change. Thus the equality of ideals holds for the original $S$ as well.
\end{proof}

\subsection{Comparison with algebraic \texorpdfstring{$K$}{K}-theory}
\begin{proof}[Proof of Theorem~\ref{csintegral}]
Again it suffices to consider the prime $2$ and the cases $e_n\ne0$. Enlarge $S$ to contain the dyadic places and put $A=\OO_{E,S}$, $K=K_{2n-2}(A)\{2\}$ and $M=M_{n,2}(E)$. We use the edge maps in the spectral sequence for algebraic $K$-theory with $\Q_2/\Z_2$ coefficients of \cite[Theorems 6.3, 6.7 and 6.9]{RW}. Here $K_j(A;\Q_2/\Z_2)$ denotes the direct limit of $K$-theory with coefficients $\Z/2^b$, with the transition maps induced by the inclusions into $\Q_2/\Z_2$. Their edge map in degree $2n-1$ is an isomorphism to $H^1_{\rm et}(A,\Q_2/\Z_2(n))$ for $E$ totally imaginary, and also for $E$ with real places and $n\equiv2\pmod4$. For $E$ with real places and $n\equiv0\pmod4$ it is injective, with image the kernel of restriction of this cohomology to the real places. These are natural maps, not just the abstract group isomorphisms of the calculation of torsion in \cite[Theorem 6.14]{RW}. To apply them to $A$ rather than the ring of $2$-integers, use the compatible residue maps in \cite[(6.4) and (6.10)]{RW}: project their residue terms to the primes outside $S$, so the kernels are the groups for $A$. The comparison on the residue terms is an isomorphism.

The universal coefficient sequence in degree $2n-1$ identifies $K$ with the quotient of $K_{2n-1}(A;\Q_2/\Z_2)$ by its maximal divisible subgroup. Indeed the kernel of the surjection to $K$ is the divisible group $K_{2n-1}(A)\otimes\Q_2/\Z_2$, and $K$ is finite. Likewise the coefficient sequence for the Tate twist identifies $M$ with the quotient of $H^1_{\rm et}(A,\Q_2/\Z_2(n))$ by its maximal divisible subgroup, the image of the rational degree-one group, since the degree-two group is finite and its rationalization vanishes. In the real restriction case the target of restriction in degree one is finite, so the maximal divisible subgroup is contained in the kernel of restriction. The local connecting homomorphism identifies $H^1(\mathbb R,\Q_2/\Z_2(n))$ with $H^2(\mathbb R,\Z_2(n))=\Z/2$ for even $n$. It follows by naturality that after quotienting by the divisible subgroups the edge map gives $K\simeq M$ in the first two cases, and in the last case an exact sequence
\begin{equation}\label{csreal}
 0\longrightarrow K\longrightarrow M\xrightarrow{\mathrm{res}_\infty}
 \bigoplus_{w\text{ real in }E}\Z/2\longrightarrow0.
\end{equation}
The surjectivity is also given by \cite[Corollary 6.11]{RW} before the further localization. All maps commute with automorphisms of $E$. The quotient by divisible subgroups is necessary when $E$ is not totally real, since $K_{2n-1}(A)$ can then have positive rank.

Each real place of $F$ remaining real in $E$ supplies a free $G$-orbit of real places of $E$, and these exhaust them. Thus the right-hand module in \eqref{csreal} is $(R_2/2R_2)^t$. Lemma~\ref{csfitextension} gives $\operatorname{Fitt}^0_{R_2}(M)=2^t\operatorname{Fitt}^0_{R_2}(K)$ when $n\equiv0\pmod4$; in the other nonvanishing cases the two ideals agree. Together with Theorem~\ref{cscohgeneral} this proves the asserted formula at $2$. The Euler factors at the dyadic places are $2$-adic units, and the even $K$-group at $2$ is unchanged by inverting those primes, by Quillen's finite-field calculation as in Lemma~\ref{loc}. Hence the equality holds for the original $S$. At odd primes it holds by \cite[Corollary 12.6]{JN}, as noted above.

Annihilators and Fitting ideals of finite modules commute with the flat extensions of scalars to $\Z_p$. For annihilators this follows by taking the kernel of the action on a finite set of generators. The equality at all primes implies equality of the two fractional ideals of $\Z[G]$: clear denominators, and compare the quotients of their sum by either ideal, which vanish after all completions. Finally let $H=\langle c_v:v\text{ real in }F\rangle$ when $F$ is totally real and $e_n\ne0$, and let $\varepsilon$ be the character of $H$ taking $c_v$ to $(-1)^n$. The group $H$ is generated by the $s$ complex conjugations which are nontrivial, so $|H|$ divides $2^s$. Consequently $2^{a_n}e_n=(2^{a_n}/|H|)\sum_{h\in H}\varepsilon(h)h\in\Z[G]$ when $e_n\ne0$, and is zero otherwise. Thus both sides of \eqref{csformula} are integral ideals, as claimed.
\end{proof}

For example, take $E=\Q(\sqrt{-1})$, $F=\Q$, $n=2$ and $S=\{\infty,2\}$. If $j$ denotes complex conjugation, then $\Theta_S(-1)=(1+j)/24$, $W_{2,2}(E)\simeq\Z/8$ with trivial action, and $K_2(\OO_E)\{2\}=0$ by \cite[Proposition 6.13 and Theorem 6.14]{RW} (there is one dyadic prime and the class group is trivial). The left side of \eqref{csformula} at $2$ is $2e_n R_2$, whereas $e_n\operatorname{Fitt}^0_{R_2}(K_2(\OO_E)\{2\})=e_nR_2$. Thus the complexification factor cannot in general be omitted. For $E=F$ totally real and $S$ the infinite places, the formula recovers Corollary~\ref{weighted} and in weight two the Birch--Tate formula.

\begin{corollary}[Coates--Sinnott conjecture]\label{csorigcor}
For every finite abelian extension of number fields and every $n\ge2$,
\begin{equation}\label{csoriginal}
 \operatorname{Ann}_{\Z[G]}(K_{2n-1}(\OO_E)_{\rm tors})\Theta_S(1-n)
 \subseteq\operatorname{Fitt}^0_{\Z[G]}K_{2n-2}(\OO_{E,S})
 \subseteq\operatorname{Ann}_{\Z[G]}K_{2n-2}(\OO_{E,S}).
\end{equation}
In particular the conjecture of \cite[Conjecture 1.4]{JN} holds, as do the formulations of \cite[Conjectures 1.3 and 1.9]{PopescuCS} and the original conjecture of Coates and Sinnott \cite[Conjecture 1]{CS}.
\end{corollary}
\begin{proof}
In the cases of nonvanishing the natural comparison gives a $G$-equivariant surjection from $K_{2n-1}(\OO_E)_{\rm tors}$ to $W_n(E)$, prime by prime. At odd primes this follows from Quillen--Lichtenbaum. At $2$ one may use the even-degree edge map $K_{2n}(\OO_E[1/2];\Q_2/\Z_2)\to H^0(E,\Q_2/\Z_2(n))$ of \cite[Theorems 6.3, 6.7 and 6.9]{RW}. It is an isomorphism if $E$ is totally imaginary or $n\equiv0\pmod4$, and a surjection with real-place kernel if $n\equiv2\pmod4$. The universal coefficient sequence identifies its source with $K_{2n-1}(\OO_E[1/2])\{2\}$ since the even $K$-group is finite. Inverting $2$ preserves the two-primary torsion by Lemma~\ref{loc}. This also recovers the torsion comparison from \cite[Proposition 2.1]{KolsterSands}. Thus $\operatorname{Ann}_{\Z[G]}(K_{2n-1}(\OO_E)_{\rm tors})\subseteq\operatorname{Ann}_{\Z[G]}W_n(E)$ whenever $e_n\ne0$. The factor $2^{a_n}e_n$ is integral by Theorem~\ref{csintegral}, so \eqref{csformula} implies \eqref{csoriginal}. For $e_n=0$ the inclusion holds by vanishing.

For the cohomological formulation, $2^s e_n$ is likewise integral. Hence \eqref{csgeneralformula} implies the annihilation of $M_{n,p}(E)$. The coefficient sequence identifies $W_{n,p}(E)$ with the torsion in $H^1_{\rm et}(\OO_E[1/p],\Z_p(n))$. Localization gives an injection from $H^2_{\rm et}(\OO_E[1/p],\Z_p(n))$ to $M_{n,p}(E)$: the preceding residue terms are $H^0(k(w),\Z_p(n-1))=0$. This proves Popescu's Conjecture 1.3; his Conjecture 1.9 follows from the odd-primary comparison or directly from \eqref{csoriginal} and localization. Indeed $K_{2n-2}(\OO_E)$ injects into $K_{2n-2}(\OO_{E,S})$ since positive even $K$-groups of finite fields vanish.

For the original assertion over $\Q$, take $S=S_f$ and a positive integer $b$ prime to the conductor $f$ of $E$. For each prime $p$ not dividing $b$, the Artin automorphism $(b,E)$ acts on $W_{n,p}(E)$ by $b^n$: the automorphism with exponent $b$ on the $p$-power roots of unity and on the $f$th roots of unity is compatible on their intersection. If $p$ divides $b$, it does not divide $f$. The field $E$ is unramified at $p$, so its intersection with $\bigcup_j\Q(\mu_{p^j})$ is $\Q$, by total ramification of the latter fields at $p$. In that case $W_{n,p}(E)=W_{n,p}(\Q)$ is annihilated by $w_n(\Q)$. In either case $w_n(\Q)(b^n-(b,E))$ annihilates $W_{n,p}(E)$. It therefore lies in $\operatorname{Ann}_{\Z[G]}W_n(E)$. Theorem~\ref{csintegral} and injectivity of localization on the even $K$-group now give the original conjecture.
\end{proof}

\subsection{A relative CM formula at odd primes}
Let $E/F$ be a CM quadratic extension with quadratic character $\chi$, let $p$ be odd and let $n\ge3$ be odd. For a $\Z_p[\Gal(E/F)]$-module $M$, write $M^-$ for its negative eigenspace under complex conjugation. Then the known odd-primary refined Coates--Sinnott equality \eqref{csref} gives
\[
 \frac{\zeta_E^*(1-n)}{\zeta_F^*(1-n)}=L(1-n,\chi)
 \sim_p\frac{\#(K_{2n-2}(\OO_E)\otimes\Z_p)^-}{\#(K_{2n-1}(\OO_E)\otimes\Z_p)^-}.
\]
Indeed the two zeta functions have the same order of vanishing and Artin factorization gives their quotient. On the minus component the odd $K$-group is finite by the equivariant Borel rank formula. Apply \eqref{csref} with $S$ consisting of the infinite, ramified and $p$-adic places. The ramified primes have no Euler factor in the quadratic $L$-function and contribute zero to the minus part of the localization sequence because complex conjugation acts trivially on their residue fields. The factors at $p$ are $p$-adic units. Localization and the odd-primary comparison give the displayed formula.
\section{The higher Coates--Sinnott conjectures of Yin}\label{highercs}
\subsection{Higher Fitting ideals of Tate modules}
We use the notation of Section~\ref{introhigher} for an abelian CM extension $K/F$ of a totally real field, an odd prime $p$ and $n\ge2$. Thus $R=\Z_p[G]$, $H=eH^2_{\rm et}(\OO_{K,S},\Z_p(n))$ and $\Lambda_K=\Z_p[[\Gal(\mathcal K/F)]]$. As in \cite[Theorem 4.1 and Conjecture 4.2]{Yin}, we assume that the cyclotomic $\mu$-invariant of $K(\mu_p)$ vanishes. Section~\ref{selmerhigher} gives a formulation using Selmer modules for arbitrary $\mu$.

For a nonempty finite set $T$ of finite places of $F$ disjoint from $S$, write $T$ also for the places over $T$ at any layer. Let $\mathcal K_T^\times$ consist of elements of $\mathcal K^\times$ that are units at these places and have residue $1$ there. Write $\operatorname{Div}_{\mathcal K,T}$ for the direct limit of the free abelian groups of finite-place divisors outside $T$ in finite layers, under extension of divisors. Let $\operatorname{div}$ be the principal divisor map from $\mathcal K_T^\times$ to this group, and let $\operatorname{Div}_{\mathcal K}(S\setminus S_p)$ be the subgroup supported at the finite places of $S$ away from $p$. Put, for $m=p^a$ with $a\ge1$,
\[
 \mathcal K^{(m)}_{S,T}=\{f\in\mathcal K_T^\times:\operatorname{div}(f)\in m\operatorname{Div}_{\mathcal K,T}+\operatorname{Div}_{\mathcal K}(S\setminus S_p)\}.
\]
The $p$-power torsion groups of the abstract number-field $1$-motive $\mathcal M^{\mathcal K}_{S,T}$ (an algebraic construction from the $p$-primary ray class group and the divisors supported on $S\setminus S_p$) have the following explicit description on the minus part, i.e. the subgroup on which $j$ acts by $-1$:
\begin{equation}\label{gpdefinition}
 (\mathcal M^{\mathcal K}_{S,T}[m])^-=\left(\mathcal K^{(m)}_{S,T}/(\mathcal K_T^\times)^m\right)^-.
\end{equation}
This is the canonical isomorphism of \cite[Proposition 3.2 and Corollary 3.4]{GreitherPopescu}. In the full group the additional quotient by units congruent to $1$ at $T$ has trivial minus part. The transition map from exponent $p^{a+1}$ to $p^a$ is induced by the identity on representatives. Put
\[
 V_T=T_p(\mathcal M^{\mathcal K}_{S,T})^-=\varprojlim_a (\mathcal M^{\mathcal K}_{S,T}[p^a])^-,\qquad B_T=V_T(n-1)_\Gamma.
\]
Under the stated $\mu=0$ hypothesis $V_T$ is finite free over $\Z_p$, with associated divisible torsion group $V_T\otimes_{\Z_p}\Q_p/\Z_p$ \cite[\S\S2.1, 3.1]{GreitherPopescu}. The twist by $n-1$ multiplies the Galois action by the $(n-1)$st power of the cyclotomic character when $\mu_p\subseteq K$. For general $K$ we use the twist over $K(\mu_p)$ followed by descent at the finite layer, as in \cite[\S6.2]{Yin}.

\medskip\noindent\textbf{Yin's Conjecture 4.2 (module-theoretic higher Coates--Sinnott).} For every $r\ge1$,
\begin{equation}\label{yin42}
 \operatorname{Fitt}^r_R(H)=\sum_T\operatorname{Fitt}^r_R(B_T).
\end{equation}
The sum runs over the nonempty finite sets $T$ disjoint from $S$. Including $S_p$ in $S$ incorporates the inversion of $p$ in Yin's cohomology group and gives the same group of divisors at $S\setminus S_p$ and the same allowable sets $T$. For $r=0$, equality follows from \eqref{csref}, the description of the annihilator by auxiliary Euler factors in \cite[Lemma 6.9]{GreitherPopescu}, and the equivariant main conjecture for $V_T$. Both modules vanish on the complementary idempotent of $R$, where all their Fitting ideals are the unit ideal.

Yin proves \eqref{yin42} away from the exceptional character and when $H^1_{\rm et}(\OO_{K,S},\Z_p(n))_{\rm tors}$ has vanishing Tate cohomology for every subgroup of $G$ \cite[Theorem 6.1 and \S6.5]{Yin}. His Lemma 6.3 gives equality after multiplying both sides by the annihilator of that cyclic torsion group. We obtain equality of the ideals themselves by using restriction at individual auxiliary primes. Section~\ref{yinresolution} treats the formulation in terms of special values.

\begin{theorem}\label{highermodule}
Under the hypotheses of Yin's Conjecture 4.2, equality \eqref{yin42} holds for all $r\ge0$. The sum on the right can be taken over singleton sets $T=\{v\}$.
\end{theorem}
\subsection{Relative cohomology and auxiliary prime restrictions}\label{relativecs}
For a finite layer $L$ of $\mathcal K/K$, put $X_L=\Spec\OO_{L,S}$ and $Z_{L,T}=\coprod_{w\mid T}\Spec k(w)$, where $w$ runs over the places of $L$ above $T$. Write $R\Gamma$ for derived \'etale global sections. For $M$ one of the coefficient sheaves $D(n)=\Q_p/\Z_p(n)$, $\Z_p(n)$ or $\Z/p^a(n)=\Z_p(n)/p^a\Z_p(n)$, define the relative cohomology complex as the shifted mapping cone
\[
 C_T(L,M)=\operatorname{Cone}\big(R\Gamma(X_L,M)\longrightarrow R\Gamma(Z_{L,T},M)\big)[-1].
\]
At $\mathcal K$ and with torsion coefficients, we take the filtered direct limit of the finite-layer complexes, which agrees with continuous cohomology at the infinite layer. The constructions are natural for restriction and field automorphisms.

\begin{lemma}\label{relcomparison}
Assume $\mu_p\subseteq K$ and the stated vanishing of $\mu$. There is a natural $R$-linear isomorphism
\[
 B_T\simeq eH^2(C_T(K,\Z_p(n))).
\]
Under it the map to $H$ is the natural map from relative to ordinary cohomology, and is surjective.
\end{lemma}
\begin{proof}
Let $m=p^a$ and write $\mu_m=\Z/m(1)$. Relative Kummer theory identifies $H^1(C_T(L,\mu_m))$ with the classes of $f\in L^\times$ that have residue $1$ at the places over $T$ and valuations divisible by $m$ outside $S$, modulo $m$th powers of elements of residue $1$ over $T$. Indeed a class is a $\mu_m$-torsor on $X_L$ with a chosen trivialization over $Z_{L,T}$. Equivalently it is a line bundle with a trivialization of its $m$th tensor power and compatible trivializations at the places over $T$.

Choose a rational section of the line bundle which is regular and nonvanishing at these places and has the prescribed residues. Such a section exists by weak approximation. Its $m$th power, evaluated under the given trivialization, is an $f$ with the required valuation and residue conditions. Changing the section multiplies $f$ by an $m$th power of an element of residue $1$. Conversely $\operatorname{div}(f)/m$ outside $S$ determines the line bundle, and $f$ supplies the tensor-power trivialization with its specified residues. The two constructions are inverse.

At the infinite layer the divisor groups at $p$ are $p$-divisible because the cyclotomic tower is eventually totally ramified there. Divisors at other finite places extend without ramification. The Kummer description over $\mathcal K$ is therefore the quotient in \eqref{gpdefinition} before applying the minus projector.

The inclusion $\mu_{p^a}\hookrightarrow\mu_{p^{a+1}}$ sends a representative $f$ to $f^p$. In the divisor-class description of \cite[Proposition 3.2]{GreitherPopescu}, write $\widehat D$ for the $p$-primary ray class of a divisor $D\in\operatorname{Div}_{\mathcal K,T}$, and take $x\in\operatorname{Div}_{\mathcal K}(S\setminus S_p)$. The pair $(\widehat D,x)$ represents $f$ when $p^aD-x=\operatorname{div}(f)$. The inclusion on torsion sends it to $(\widehat D,px)$, represented by $f^p$. Multiplication by $p$ in the other direction replaces it by $(p\widehat D,x)$ and leaves $f$ unchanged.
Since $\mathcal K$ contains all $p$-power roots of unity, $\Z_p(n-1)$ is trivial on its absolute Galois group. Twisting the remaining Galois action takes the minus part to the $e$-part. Passing to direct limits over $a$ gives
\begin{equation}\label{relativediv}
 eH^1(C_T(\mathcal K,D(n)))\simeq V_T(n-1)\otimes\Q_p/\Z_p.
\end{equation}
The identification of $e$ with the indicated sign is valid since $j$ acts on $\Z_p(n-1)$ by $(-1)^{n-1}$.

The relative degree-zero group for $D(n)$ vanishes since $T$ is nonempty and a global invariant injects into each residue invariant group. Apply Hochschild--Serre descent to the two terms of the cone, using residue-field descent and induction from the decomposition group at each prime over $T$ for the local term. The relative degree-one edge is then an isomorphism
\[
 eH^1(C_T(K,D(n)))\simeq\big(V_T(n-1)\otimes\Q_p/\Z_p\big)^\Gamma,
\]
using \eqref{relativediv}. The left side is finite by the long exact sequence of the relative complex. In fact $H^0(k(w),D(n))$ is finite because $(Nw)^n\ne1$ for each place $w$ of $K$ over $T$. Also $eH^1(X_K,D(n))\simeq H$ by the coefficient sequence and rational vanishing. In degree one the latter vanishing follows from Quillen--Lichtenbaum and Borel's equivariant rank theorem, since the regulator space has the opposite sign at $j$. In degree zero it follows from the infinite cyclotomic image, and in degree two from the finiteness of $H$.

Put $V=V_T(n-1)$ and fix a topological generator $\gamma$ of $\Gamma$. If $V\otimes\Q_p$ contained a nonzero vector fixed by $\Gamma$, its span would give infinitely many invariants in $V\otimes\Q_p/\Z_p$, contradicting finiteness. Thus $\gamma-1$ is invertible on $V\otimes\Q_p$. The connecting map for
$0\to V\to V\otimes\Q_p\to V\otimes\Q_p/\Z_p\to0$ identifies the invariants of the last group with $H^1(\Gamma,V)=V_\Gamma$.

The $e$-part of the rational relative complex is acyclic. The global rational term vanishes as above, and the local rational term vanishes because $(Nw)^n-1$ is invertible over $\Q_p$. The connecting map therefore identifies $eH^1(C_T(K,D(n)))$ with $eH^2(C_T(K,\Z_p(n)))$. The latter maps onto $H$ since the residue-field complex is supported in degrees zero and one. All these maps are equivariant.
\end{proof}

To obtain presentations of the modules $B_T$ from this comparison, we construct a finite free model for the global complex together with its restriction maps at the auxiliary primes.

Since $p$ is odd and $S$ contains the primes above $p$, $G_S(F)$ has $p$-cohomological dimension at most two. For finite $p$-primary coefficients its cohomology is finite and agrees with \'etale cohomology on $\Spec\OO_{F,S}$ \cite[Chapters VIII and X]{NSW}. We write $R\Gamma(G_S(F),-)$ for the complex of continuous cochains.

Each local factor $A$ of $eR$ is of the form $\mathcal O[P]$, where $P$ is the Sylow $p$-subgroup of $G$ and $\mathcal O$ is obtained from $\Z_p$ by adjoining values of a character of the prime-to-$p$ part of $G$. The latter group algebra splits into unramified factors. The group algebra of $P$ over each residue field is local, since its augmentation ideal is nilpotent. Write $\mathfrak m$ for the maximal ideal of $A$, $k=A/\mathfrak m$, and $\overline g$ for the image in $A$ of the restriction to $K$ of $g\in G_S(F)$. The cyclotomic character $\kappa_p$ factors through $G_S(F)$. Define the rank-one coefficient module $A(\rho)$ by the scalar action
\[
 \rho(g)=\kappa_p(g)^n\overline g^{-1}\in A^\times.
\]
Shapiro's lemma identifies $C=R\Gamma(G_S(F),A(\rho))$ with the $A$-factor of $R\Gamma(X_K,\Z_p(n))$. The induced module carries the usual left $G$-action, and the Galois action on its basis uses inverse restriction as in $\rho$. For a finite prime $v\notin S$, write $\operatorname{Frob}_v$ for arithmetic Frobenius in $G_S(F)$, taken up to conjugacy. The compatible Shapiro identification for the residue fields gives
\[
 L_v=[A\xrightarrow{\rho(\operatorname{Frob}_v)-1} A]
 \quad\text{in degrees }0,1.
\]
This is the usual Frobenius complex for a procyclic residue Galois group. On the summand on which the prime-to-$p$ part acts nontrivially, Frobenius minus one is invertible and the complex is acyclic.

$C$ has a finite free representative in degrees $0,1,2$, with derived reduction $R\Gamma(G_S(F),k(\bar\rho))$ for $\bar\rho=\rho\bmod\mathfrak m$. To see this, give each finitely generated $A$-module $M$ the scalar action $\rho$. Continuous cochains in each degree are exact functors of $M$. A surjection admits a continuous section of sets by choosing lifts of a $\Z_p$-basis of the free summand and representatives for the finite summand of the target. Cohomology of such compact coefficients vanishes above degree two by reducing modulo powers of $p$ and taking inverse limits. The derived inverse-limit terms vanish by finiteness at each layer.

The functor of degree-two cocycles is exact as well. The coboundary of a lift of a degree-two cocycle is a degree-three cocycle in the kernel of the coefficient surjection. It is a boundary there, so subtracting a cochain with that coboundary gives a cocycle lift. Finite presentations identify each of these exact functors with tensoring by its value on $A$. Testing on the finitely generated ideals of $A$ shows that these values are flat. Thus the cochain complex truncated at degree two by its cocycles is a bounded flat complex which computes cohomology after base change, compatibly with restriction to the complexes $L_v$.

The cohomology of $C$ is finitely generated by its arithmetic interpretation. Over the Noetherian local ring $A$, take a bounded-above minimal free resolution of $C$ with finite free terms. Its differentials vanish modulo $\mathfrak m$. As the derived reduction is supported in degrees $0,1,2$, the free terms outside those degrees vanish. We fix this representative and lift each restriction to a chain map $C\to L_v$. Its reduction computes the residual restriction on cohomology.

\begin{proof}[Proof of Theorem~\ref{highermodule}]
First assume $\mu_p\subseteq K$. It suffices to prove equality in each local factor $A$ above, since Fitting ideals commute with change of ring and the complementary factor $(1-e)R$ contributes the unit ideal on both sides. Write $H_A$ and $B_{v,A}$ for the factors of $H$ and $B_{\{v\}}$. The surjections in Lemma~\ref{relcomparison} give $\operatorname{Fitt}^r_A(B_{v,A})\subseteq\operatorname{Fitt}^r_A(H_A)$ for every $v$. The same lemma gives the inclusion for arbitrary nonempty $T$.

Suppose first that the residual rank-one character $\bar\rho:G_S(F)\to k^\times$ is nontrivial. Chebotarev's density theorem, applied to the finite quotient defined by this character, gives a prime $v\notin S$ with $\bar\rho(\operatorname{Frob}_v)\ne1$. Then the local complex $L_v$ is acyclic, because its differential is a unit. The relative complex is thus isomorphic in the derived category to $C$ and $B_{v,A}\simeq H_A$. This yields the desired equality.

Suppose now that $\bar\rho=1$. This is the exceptional component with character $\omega^n$ on the prime-to-$p$ part of $G$. Since $H^0(G_S(F),k)=k$, the minimal complex has degree-zero term of rank one. Write $b$ for its degree-one rank. The rational complex is acyclic by the parity argument in Lemma~\ref{relcomparison}, so the degree-two rank is $b-1$. Thus $b\ge1$ and the complex has the form
\[
 A\xrightarrow{d}A^b\xrightarrow{Q}A^{b-1},\qquad H_A=\operatorname{coker}Q.
\]
For each $v\notin S$ the degree-zero component of $C\to L_v$ is a unit because it induces an isomorphism on constant degree-zero classes modulo $\mathfrak m$. Choose the two local bases simultaneously so that this component is $1$. Denote the degree-one component by a row $\ell_v\in A^{1\times b}$. The mapping cone shifted by $-1$ then has degree-zero term $A$, degree-one term $A^b\oplus A$, and degree-two term $A^{b-1}\oplus A$. Its first differential has the form $(d,1)$ up to sign, so one can cancel the degree-zero term and the last summand of degree one. The remaining differential sends $x$ to $(Qx,\ell_vx)$ after a choice of sign on the last summand. Lemma~\ref{relcomparison} gives the presentation
\begin{equation}\label{stackmatrix}
 B_{v,A}=\operatorname{coker}\begin{pmatrix}Q\\\ell_v\end{pmatrix}.
\end{equation}
Because the differentials of the minimal complex vanish after reduction, $k^b$ identifies with $H^1(G_S(F),k)$, the space of continuous additive homomorphisms $G_S(F)\to k$. The reduced row $\overline\ell_v$ evaluates such a homomorphism on $\operatorname{Frob}_v$, up to a nonzero scalar from the local coordinates. The intersection of the kernels of a basis is an open normal subgroup. Chebotarev realizes every element of the resulting finite abelian quotient as a Frobenius outside $S$, so the common kernel of the evaluation rows is zero. Choose finitely many rows spanning the $k$-linear dual of $k^b$. Their lifts generate $A^{1\times b}$ by Nakayama's lemma.

Let $r$ satisfy $0\le r\le b-1$ and set $q=b-1-r$. Each generator of $\operatorname{Fitt}^r_A(H_A)$ is a $q$-rowed minor of $Q$. Fix such a minor and a column index $i$ not among its $q$ columns, which exists since $q\le b-1$. Adjoining the standard row with a single $1$ in column $i$, and adjoining column $i$, gives a $(q+1)$-rowed minor of the resulting stacked matrix equal up to sign to the original minor. Since the standard row is an $A$-linear combination of the rows $\ell_v$, linearity of the determinant in that row expresses the original minor as an $A$-linear combination of $(q+1)$-rowed minors of the matrices in \eqref{stackmatrix}. They generate $\operatorname{Fitt}^r_A(B_{v,A})$. When $q=0$ this argument says that $1$ is a linear combination of entries of the rows, with the same conclusion. For $r\ge b$ both sides are the unit ideal by the number of generators in these presentations. This proves the reverse inclusion for all $r$ in the exceptional component, without cancellation of the annihilator. Combining the local factors proves the desired equality for $\mu_p\subseteq K$.

For general $K$, apply the result to $\widetilde K=K(\mu_p)$. Its degree over $K$ divides $p-1$. Taking invariants or coinvariants for this group is exact by averaging, and the natural quotient $\Z_p[\Gal(\widetilde K/F)]\to R$ identifies the corresponding projected cohomology groups and the modules $B_T$ after change of ring. This is the descent used in \cite[Lemma 6.1]{Yin}, based on the finite-layer comparison and the functoriality of the Tate modules. It can also be seen from Lemma~\ref{relcomparison} and the same prime-to-$p$ descent, using the descent definition of the twist when $\mu_p\not\subset K$. Fitting ideals commute with this quotient, so equality for $\widetilde K$ implies equality for $K$. The auxiliary primes remain the same primes of $F$, since $S$ contains all places over $p$. This proves the theorem.
\end{proof}

\subsection{Selmer modules and the infinite-level formula}\label{selmerhigher}
We keep the notation for $K/F$, $S$ and $T$, with arbitrary cyclotomic $\mu$-invariant. We first work with $\mu_p\subseteq K$ and then descend through $K(\mu_p)/K$.

For a finite layer $J$ of $\mathcal K/K$, let $J_T^\times$ be the subgroup of elements congruent to $1$ at the places above $T$. If $Y_{J,S,T}$ is the free abelian group on the finite primes outside $S\cup T$, the divisor map induces a map from $\operatorname{Hom}_{\Z}(Y_{J,S,T},\Z)$ to $\operatorname{Hom}_{\Z}(J_T^\times,\Z)$. Its cokernel is the Selmer group $\operatorname{Sel}_S^T(J)$ of \cite[Definition 3.1]{GambheeraPopescu}, with the covariant action $(g f)(x)=f(gx)$. Write
\[
 U_T=\varprojlim_J(\operatorname{Sel}_S^T(J)\otimes\Z_p)^-,
 \qquad P_T=(U_T(n-1))_\Gamma.
\]
The limit maps are restrictions of homomorphisms. Denote the Pontryagin dual with the covariant action by $M^{\vee_{\rm cov}}$. It consists of homomorphisms to $\Q_p/\Z_p$, continuous when $M$ is compact. Write $\Lambda_K^-$ for the direct factor for the idempotent $(1-j)/2$ and put $R_e=eR$.

\begin{theorem}\label{selmerhigherthm}
For every $r\ge0$, the following equality holds without the hypothesis $\mu=0$:
\[
 \operatorname{Fitt}_{R_e}^r(H)=\sum_T\operatorname{Fitt}_{R_e}^r(P_T).
\]
The sum can be taken over singleton sets $T=\{v\}$.
\end{theorem}
\begin{proof}
Let $\mathcal D_T$ be the direct limit, with transition maps $f\mapsto f^p$, of the quotients of elements of $\mathcal K_T^\times$ having valuations divisible by $p^a$ outside $S$, modulo $(\mathcal K_T^\times)^{p^a}$, for $a\ge1$. This is the group $\mathcal M_S^T(\mathcal K)$ of \cite[Definition 7.2]{GambheeraPopescu}, whose divisor condition involves only the places outside $S$. Their Proposition 7.10(2) gives $U_T\simeq(\mathcal D_T^-)^{\vee_{\rm cov}}$.

The Kummer argument in Lemma~\ref{relcomparison}, before the step that replaces the direct limit by a divisible group, gives
\[
 eH^1(C_T(\mathcal K,\Q_p/\Z_p(n)))\simeq \mathcal D_T^-(n-1).
\]
As in that lemma, relative degree-zero cohomology vanishes since $T$ is nonempty, and descent identifies the finite-layer relative degree-one group with the $\Gamma$-invariants. The connecting map identifies this group with relative degree-two cohomology with $\Z_p(n)$ coefficients. Covariant duality commutes with twisting, with the same twist on the dual, and turns invariants of a discrete torsion group into coinvariants of its compact dual. Hence
\begin{equation}\label{relSelmer}
 P_T^{\vee_{\rm cov}}\simeq eH^2(C_T(K,\Z_p(n))).
\end{equation}
Applying the presentation argument in the proof of Theorem~\ref{highermodule} to the right side of \eqref{relSelmer} gives the formula with $P_T^{\vee_{\rm cov}}$ in place of $P_T$.

By \cite[Lemma 7.22]{GambheeraPopescu}, $P_T$ is finite and admits an injective square presentation over $R_e$. The pairing that sends $(a,b)$ to the coefficient of the identity in $ab$, restricted to $R_e$, identifies the covariant $\Z_p$-dual of $R_e$ with $R_e$. Thus applying $\operatorname{Hom}_{\Z_p}(-,\Z_p)$ to this presentation gives the transposed square presentation of $\operatorname{Ext}^1_{\Z_p}(P_T,\Z_p)=P_T^{\vee_{\rm cov}}$. The two matrices have the same ideals of minors of every size. For $\mu_p\not\subset K$, the same prime-to-$p$ descent as in Theorem~\ref{highermodule} applies to \eqref{relSelmer}. Under $\mu=0$ the comparison agrees with Lemma~\ref{relcomparison} and recovers the Tate-module formula.
\end{proof}

For the infinite-level Tate-module formula we again assume $\mu=0$. Let $X_S^+$ be the plus part of the Galois group of the maximal abelian pro-$p$ extension of $\mathcal K$ unramified outside $S$. For the infinite-level conjectures in \cite[\S6.6]{Yin}, put $Y=(X_S^+(-n))^*$, where the star denotes the $\Z_p$-linear dual with action $(g f)(x)=f(g^{-1}x)$ as in \cite[Proposition 6.17]{GreitherPopescu}. Under the vanishing hypothesis $Y$ is finitely generated over $\Lambda_K$. If necessary the twist is defined after adjoining $\mu_p$ and descending.
\begin{theorem}\label{yin61}
Under the hypotheses of Yin's module-theoretic conjecture, for all $r\ge0$,
\[
 \operatorname{Fitt}^r_{\Lambda_K}(Y)
 =\sum_T\operatorname{Fitt}^r_{\Lambda_K}(V_T(n-1)).
\]
In particular this gives Conjecture 6.1 of Yin, and Conjecture 6.2 follows by character specialization.
\end{theorem}
\begin{proof}
First assume $\mu_p\subseteq K$. For $a\ge0$ let $K_a$ be the layer with $[K_a:K]=p^a$, and write $\Gamma_a=\Gal(\mathcal K/K_a)$ and $\Lambda_a=\Z_p[\Gal(K_a/F)]$. The quotient map $\pi_a:\Lambda_K\to\Lambda_a$ has kernel generated by $x_a=\gamma^{p^a}-1$ for a fixed topological generator $\gamma$ of $\Gamma$. By Greither--Popescu's Proposition 6.17, applied to $K_a/F$, the $\Gamma_a$-coinvariants of $Y$ are naturally the specified parity part of $H^2_{\rm et}(\OO_{K_a,S},\Z_p(n))$. The smoothed Tate modules of the infinite tower are the same modules $V_T$ at every layer, with their finite-layer modules obtained by taking $\Gamma_a$-coinvariants. Theorem~\ref{highermodule} applies at every layer of this fixed cyclotomic tower. That theorem and base change for Fitting ideals therefore give $\pi_a(I)=\pi_a(I')$ for all $a$, where
\[
 I=\operatorname{Fitt}^r_{\Lambda_K}(Y),\qquad
 I'=\sum_T\operatorname{Fitt}^r_{\Lambda_K}(V_T(n-1)).
\]
Both are ideals of the compact Noetherian completed group ring $\Lambda_K$ and are closed. Explicitly, an ideal has a finite generating set by Noetherianity, so it is the image of a continuous homomorphism from a finite product of the compact ring and hence is closed. Moreover $x_a\to0$ in the topology of the completed group ring. Equality of the images gives $I\subseteq I'+x_a\Lambda_K$ for every $a$. Since the ideals $x_a\Lambda_K$ are eventually contained in any given open ideal, closedness of $I'$ gives $I\subseteq I'$. Interchanging them gives equality. For general $K$ the argument uses the descended finite-layer equality of Theorem~\ref{highermodule}, with the same descent convention for both twisted modules.

Under the assumption $K\cap F_\infty=F$ of Yin's Conjecture 6.2, restriction identifies $\mathcal G$ with $G\times\Gamma$. For a character $\psi\colon G\to\overline{\Q}_p^\times$, let $\Z_p[\psi]$ be the ring generated by its values over $\Z_p$. Evaluating the group-ring coefficients at $\psi$ gives $\Lambda_K\to\Z_p[\psi][[\Gamma]]$. Extension of scalars carries the equality to this ring because Fitting ideals and sums of ideals commute with it. This is Conjecture 6.2.
\end{proof}

\subsection{Formulations in terms of special values}\label{yinresolution}
Assume $\mu_p\subseteq K$. For $T$ as above and $N,s\ge1$, an auxiliary extension in \cite[Definition 3.1]{Yin} is a compositum $L=L_0K$ where $L_0/F$ is abelian, totally real and unramified at $T$, with
\[
 L_0\cap\mathcal K=F,\qquad \Gal(L_0/F)\simeq(\Z/p^{2N})^s.
\]
We use $S_L=S\cup S_{\rm ram}(L/F)$, where $S_{\rm ram}(L/F)$ consists of the finite places of $F$ ramified in $L$. The same symbols denote the sets of places above them in the relevant extensions. The auxiliary special values omit the Euler factors at $S_L$, in accordance with the imprimitive convention in \cite[\S\S3.1--3.2 and 4.3]{Yin}. The enlargement at ramified places is explicit in the related formulation of \cite[\S4.6]{Snellman}.

Let $L_\infty$ denote the cyclotomic $\Z_p$-extension of $L$, $\mathcal G_L=\Gal(L_\infty/F)$ and $\Lambda_L=\Z_p[[\mathcal G_L]]$. Choose cyclic generators $\sigma_i$ of $\Gal(L_0/F)$ and put $X_i=\sigma_i-1$. The disjointness gives an isomorphism
\[
 \Lambda_L\simeq\Lambda_K[X_1,\ldots,X_s]/((1+X_i)^{p^{2N}}-1:1\le i\le s),
\]
For a multi-index $I=(i_1,\ldots,i_s)$ of nonnegative integers put $|I|=\sum_j i_j$ and $X^I=X_1^{i_1}\cdots X_s^{i_s}$. The coefficient of $X^I$ in a polynomial representative is well defined modulo $p^N$ for $|I|\le p^N$. Indeed,
\[
 v_p\binom{p^{2N}}{i}\ge 2N-v_p(i)\ge N \qquad (1\le i\le p^N),
\]
so the defining relations and their polynomial multiples have zero coefficients in these degrees modulo $p^N$. Denote the coefficient map by $\partial_I\colon\Lambda_L\to\Lambda_K/p^N$. These are Yin's Kolyvagin derivatives.

Let $\Theta_{L,S_L}^{\infty}(1-n)$ denote the unsmoothed equivariant $p$-adic $L$-element at weight $1-n$, with finite-layer values $\Theta_{L'/F,S_L}(1-n)$ for layers $L'$ containing $L$. The smoothed element $\Theta_{L,S_L,T}^{\infty}(1-n)$ is obtained by multiplying by the factors $\delta_v=1-(Nv)^n(\sigma_v^\infty)^{-1}$ for $v\in T$, where $\sigma_v^\infty$ denotes Frobenius in $\mathcal G_L$. We use the same definition for the base field $K$, with $S_K=S$.

\medskip\noindent\textbf{Yin's Conjectures 3.1 and 3.2.}
For $r\le p^N$, Conjecture~3.2 identifies
$\operatorname{Fitt}^r_{e\Lambda_K/p^N}(V_T(n-1)/p^N)$
with the ideal in $e\Lambda_K/p^N$ generated by the reduction of $\Theta_{K,S,T}^{\infty}(1-n)$ and the coefficients $\partial_I(\Theta_{L,S_L,T}^{\infty}(1-n))$ for the permitted $L$ and $|I|\le r$. Conjecture~3.1 is the corresponding equality for $V_T$ at argument zero in the minus component.

\medskip
For the Stickelberger formulation, let $I_{\mathcal G_L}$ be the closed augmentation ideal of $\Lambda_L$. Since $\mu_p\subseteq L$, the character $\kappa_p$ factors through $\mathcal G_L$. For $a\in\Z$ let $t_a$ be the automorphism of $\Lambda_L$ induced by $g\mapsto\kappa_p(g)^a g$, extended to the total quotient ring. The unsmoothed element satisfies $\Theta_{L,S_L}^{\infty}(1-n)=t_{1-n}(\Theta_{L,S_L}^{\infty}(0))$. The product
\[
 \mathrm{Stick}_0(L/F,S,n)^\infty
 =t_{-n}(I_{\mathcal G_L})\Theta_{L,S_L}^{\infty}(1-n)
\]
is contained in $\Lambda_L$ by the smoothing theorem. Indeed,
$\delta_v=(Nv)^n(\sigma_v^\infty)^{-1}t_{-n}(\sigma_v^\infty-1)$.
Chebotarev gives density of the Frobenius elements at $v\notin S_L$ in $\mathcal G_L$, so the corresponding $\delta_v$ topologically generate the twisted augmentation ideal. At each finite layer, continuity of multiplication by the special value extends the integrality of the smoothed products to the whole ideal.

The image under $\Lambda_K/p^N\to R/p^N$ of the ideal generated by the coefficients $\partial_I$ of these products for the permitted $L,T$ and $|I|\le r$ is Yin's ideal $\mathrm{Stick}_r(K/F,S,n,N)$ in $eR/p^N$.

\medskip\noindent\textbf{Yin's Conjecture 4.3 (higher Stickelberger ideals).} For sufficiently large $N$ with $p^N\ge\#H^2_{\rm et}(\OO_{K,S},\Z_p(n))$ and $p^N\ge r$, the equality in $eR/p^N$ is
\begin{equation}\label{yin43}
 e\operatorname{Fitt}^r_{R/p^N}\big(H^2_{\rm et}(\OO_{K,S},\Z_p(n))/p^N\big)
 =\mathrm{Stick}_r(K/F,S,n,N).
\end{equation}
The congruences below use both the order $p^{2N}$ of the auxiliary cyclic factors and the omission of Euler factors at the auxiliary ramified primes. For the base field $\Q(\mu_3)$ in the examples, the vanishing of $\mu$ follows from the Ferrero--Washington theorem \cite{FerreroWashington}.

\subsection{Counterexamples at \texorpdfstring{$p=3$}{p=3}}
Put $p=3$, $F=\Q$, $K=\Q(\mu_3)$ and $\mathcal K=\Q(\mu_{3^\infty})$. For $N\ge1$ and an auxiliary extension $L=KL_0$ as above, put $D=\Gal(L_0/\Q)$ and $m=3^{2N}$, so $D\simeq(\Z/m)^s$ and $L\cap\Q(\mu_9)=K$. Write $S_L=S\cup S_{\rm ram}(L/\Q)$. Set $B=\Z_3[D]$ and let $J$ be its augmentation ideal with augmentation map $\epsilon\colon B\to\Z_3$. Choose cyclic generators $\sigma_i$ of $D$ and write $X_i=\sigma_i-1$. The plus component of $\Z_3[\Gal(L/\Q)]$ identifies with $B$ via the trivial character of $\Gal(K/\Q)$. Under this identification put $\theta=e_+\Theta_{L/\Q,S_L}(-1)\in\Q_3[D]$, where $e_+=(1+j)/2$.

\begin{lemma}\label{auxvanish}
For every $f\in B$ satisfying $\epsilon(f)\in3\Z_3$, one has $f\theta\in B$ and
\[
 f\theta\in3B+J^2.
\]
Equivalently, the coefficients of total degree at most one vanish after reduction modulo $3$.
\end{lemma}
\begin{proof}
The disjointness condition and the Chebotarev density theorem give a rational prime $v$ outside $S_L$ splitting completely in $L$ with $v\equiv4\pmod9$. The smoothing integrality theorem of Deligne--Ribet and Cassou-Nogu\`es (in the form stated in \cite[Proposition 2.3]{Yin}) shows that $(1-v^2)\theta$ belongs to $B$. Since $v_3(1-v^2)=1$, the element $w=3\theta$ belongs to $B$. For each $i$, choose a rational prime $v_i$ outside $S_L$ with Frobenius $(1,\sigma_i)$ in $\Gal(K/\Q)\times D$. In particular $v_i\equiv1\pmod3$. Applying the same integrality theorem to $(1-v_i^2\sigma_i^{-1})\theta$ gives $(1-\sigma_i^{-1})\overline w=0$ in $\mathbb F_3[D]$. Here a bar denotes reduction modulo $3$. The invariant elements of the regular group algebra are scalar multiples of the group norm $\mathcal N_D=\sum_{d\in D}d$, since invariance under translations is precisely equality of all coefficients in the group basis. Thus $\overline w=a\mathcal N_D$ for some $a\in\mathbb F_3$. In characteristic $3$,
\[
 \mathcal N_D=\prod_{i=1}^s\sum_{b=0}^{m-1}(1+X_i)^b
 =\prod_{i=1}^s X_i^{m-1}\in\overline J^2,
\]
where $\overline J$ is the image of $J$. This uses the identity $(1+X)^m-1=X^m$ in characteristic $3$.

We next show that $\epsilon(w)$ is divisible by $9$. The inertia subgroups (the subgroups acting trivially on the corresponding residue fields) of $D$ at rational primes $q\ne3$ generate $D$. The quotient by the subgroup they generate would give an abelian extension of $\Q$ unramified outside $3$. By the Kronecker--Weber theorem such an extension is contained in $\mathcal K$, so disjointness forces it to be trivial. If every such inertia subgroup had exponent dividing $m/3$, their generated subgroup would be contained in the proper subgroup $D[m/3]$ killed by $m/3$. Therefore at least one inertia subgroup has exponent $m$. At $q\ne3$ the extension is tamely ramified, its inertia is cyclic, and its order divides $q-1$ by the Frobenius conjugation relation in the abelian decomposition group. In particular $q\equiv1\pmod m$ for at least one prime $q\in S_L$. Evaluating the equivariant special value at the trivial character gives
\[
 \epsilon(\theta)=\zeta_{\Q}(-1)\prod_{q\in S_L^{\rm fin}}(1-q),
 \qquad \zeta_{\Q}(-1)=-1/12.
\]
Thus $v_3(\epsilon(\theta))\ge2N-1$ and $\epsilon(w)\in9\Z_3$.

The quotient $B/(9B+J^2)$ is freely spanned over $\Z/9$ by $1,X_1,\ldots,X_s$, with products of the $X_i$ zero. Indeed the defining group relations reduce to $mX_i=0$, which impose no relation modulo $9$. The image of $w$ in that quotient has zero constant coefficient and linear coefficients divisible by $3$. Multiplication by $f$, whose constant coefficient is divisible by $3$, therefore gives zero in the quotient. Also $\overline f\,\overline w=\epsilon(\overline f)\,\overline w=0$, by invariance of the norm. Hence $fw\in3B$ and $fw=3f\theta$. The group-ring quotient $B/J^2$ is additively $\Z_3\oplus(\Z_3/m)^s$. Since $9\mid m$, the vanishing of $3f\theta$ modulo $9B+J^2$ implies the vanishing of $f\theta$ modulo $3B+J^2$, as asserted.
\end{proof}

The coefficient maps in Yin's conjectures commute with the quotient from the completed group ring of the cyclotomic tower to the finite group ring, followed by reduction modulo $3$ and projection to the specified parity. In degrees at most one the quotient over the residual coefficient ring has basis $1,X_1,\ldots,X_s$ as in Lemma~\ref{auxvanish}, and the maps on the base coefficients leave these basis vectors fixed. We use this observation in both counterexamples below.

\begin{theorem}\label{falsehemc}
For the data
\[
 p=3,\quad F=\Q,\quad K=\Q(\mu_3),\quad S=\{\infty,3\},
 \quad T=\{19\},\quad r=1,
\]
the first Fitting ideal in each of Yin's Conjectures 3.1 and 3.2 is the unit ideal and the ideal generated by the special-value coefficients is proper. This holds for every $N\ge1$, with $n=2$ in Conjecture~3.2.
\end{theorem}
\begin{proof}
Let $A=\Lambda_K^+\simeq\Z_3[[\gamma-1]]$, where $\gamma$ generates $\Gamma=\Gal(\mathcal K/K)$. The twist $V_T(1)$ of the minus Tate module is a finitely generated $A$-module by the vanishing of $\mu$. The exact sequence of \cite[(40) in the arXiv version]{GreitherPopescu}, with the residue term of Lemma 5.22 and the cohomological identifications of Proposition 6.17 of that paper, gives
\[
 0\to e_+H^1_{\rm et}(\OO_{K,S},\Z_3(2))
 \to\Z_3/(1-19^2)\to V_T(1)_\Gamma
 \to e_+H^2_{\rm et}(\OO_{K,S},\Z_3(2))\to0.
\]
Here $19$ splits in $K$. Descent for the finite \'etale extension of $S$-integers over $\Z[1/3]$ identifies the plus parts with the cohomology over $\Z[1/3]$, since $2$ is invertible in $\Z_3$. Quillen--Lichtenbaum identifies the degree-two group with $K_2(\Z[1/3])\otimes\Z_3$, which vanishes by localization because $K_2(\Z)=\Z/2$ and $\#\mathbb F_3^\times=2$. The degree-one group is $H^0(\Q,\Q_3/\Z_3(2))$ by the coefficient sequence and rational rank zero. It has order $3$ because the square of the cyclotomic character has image $1+3\Z_3$.

Since $v_3(1-19^2)=2$, the exact sequence gives $V_T(1)_\Gamma\simeq\Z/3$. Thus $V_T(1)/(3,\gamma-1)V_T(1)$ has dimension one over $\mathbb F_3$, and Nakayama's lemma makes $V_T(1)$ cyclic. It follows that
\[
 \operatorname{Fitt}^1_{A/3^N}(V_T(1)/3^N)=A/3^N.
\]

Consider the proposed generators in Conjecture 3.2. The base smoothed special value projected to the plus part of the finite group ring is
\[
 (1-19^2)(1-3)\zeta_{\Q}(-1)=-60\in3\Z_3.
\]
For every allowed auxiliary extension, its smoothed value after the same specialization of the base coefficient ring is $f\theta$, where $f=1-19^2\sigma_{19,D}^{-1}$ and $\sigma_{19,D}$ is the Frobenius in $D$. It exists because $L_0$ is unramified at $19$. The augmentation of $f$ is divisible by $3$. Lemma~\ref{auxvanish} proves that every coefficient of degree at most one vanishes under the map $A/3^N\to\mathbb F_3$ sending $\gamma$ to $1$. Thus the entire generating ideal of Conjecture 3.2 lies in the maximal ideal $(3,\gamma-1)$ and cannot be the unit ideal.

For Conjecture~3.1, let $\chi_{-3}$ be the nontrivial quadratic character of conductor $3$ and put $e_-=(1-j)/2$. Identify the minus component of the finite group ring with $B$ via $\chi_{-3}$, viewed as the nontrivial character of $\Gal(K/\Q)$, and set $\theta_0=e_-\Theta_{L/\Q,S_L}(0)$. Smoothing at the splitting prime $v\equiv4\pmod9$ used in Lemma~\ref{auxvanish} gives $w_0=3\theta_0\in B$. The proof of that lemma gives a ramified prime $q\equiv1\pmod{3^{2N}}$ of $L_0/\Q$. Its omitted Euler factor for $\chi_{-3}$ is zero at argument zero, since $q$ splits in $K$. Hence $\epsilon(\theta_0)=0$ and $w_0\in J$.

The smoothing factor for $19$ is now $f_0=1-19\sigma_{19,D}^{-1}$ and has augmentation $-18\in9\Z_3$. Thus $f_0w_0\in9B+J^2$. Since $f_0\theta_0\in B$ by smoothing, the description of $B/(9B+J^2)$ in Lemma~\ref{auxvanish} gives $f_0\theta_0\in3B+J^2$. The base smoothed value is $(1-19)L(0,\chi_{-3})=-6$, using the Dirichlet special value $L(0,\chi_{-3})=1/3$. Therefore all analytic generators vanish in the residue field of $\Lambda_K^-$. Twisting takes cyclic modules to cyclic modules, so $V_T$ is cyclic over $\Lambda_K^-$ and its first Fitting ideal modulo $3^N$ is the unit ideal.
\end{proof}

The same coefficient vanishing gives a counterexample to the higher Stickelberger formula at the finite layer.

\begin{theorem}\label{falseyin43}
For the data
\[
 p=3,\quad F=\Q,\quad K=\Q(\mu_3),\quad n=2,
 \quad S=\{\infty,3,7\},\quad r=1.
\]
the Stickelberger ideal in Conjecture~4.3 of \cite[p.~42]{Yin} is contained in $3(\Z/3^N)$ for every $N\ge1$. The first Fitting ideal in that conjecture is the whole plus coefficient ring $\Z/3^N$.
\end{theorem}
\begin{proof}
The same degree-two descent and Quillen--Lichtenbaum comparison now give
\[
 H=e_+H^2_{\rm et}(\OO_{K,S},\Z_3(2))
 \simeq K_2(\Z[1/21])\otimes\Z_3\simeq\Z/3.
\]
For the last isomorphism, localization for $\Z\subset\Z[1/21]$ gives
\[
 0\to K_2(\Z)\to K_2(\Z[1/21])\to
 \mathbb F_3^\times\oplus\mathbb F_7^\times\to0.
\]
The vanishing of $K_2$ for finite fields gives left exactness. Right exactness follows from injectivity on units $K_1(\Z)\to K_1(\Z[1/21])$. Since $K_2(\Z)$ has order $2$, the displayed isomorphism follows on tensoring with $\Z_3$. Thus $\operatorname{Fitt}^1_{\Z/3^N}(H/3^N H)=\Z/3^N$.

Fix a permitted $L$ and let $\pi\colon\Lambda_L\to B$ be specialization to the plus component at $L$. If $a\in t_{-2}(I_{\mathcal G_L})$, then $\epsilon(\pi(a))$ is divisible by $3$. Indeed the augmentation ideal is topologically generated by the elements $g-1$, whose images under the twist and augmentation are $\kappa_p(g)^{-2}-1\in3\Z_3$.

To specialize the product with $\Theta^\infty=\Theta_{L,S_L}^{\infty}(-1)$, choose a prime $v$ splitting completely in $L$ as in Lemma~\ref{auxvanish}. Its smoothing factor $c=1-v^2(\sigma_v^\infty)^{-1}$ satisfies $c\Theta^\infty\in\Lambda_L$ and
$\pi(c\Theta^\infty)=(1-v^2)\theta$. The products $a\Theta^\infty$ and $c\Theta^\infty$ both belong to $\Lambda_L$. Applying $\pi$ to $c(a\Theta^\infty)=a(c\Theta^\infty)$ and cancelling the nonzero scalar $1-v^2$ in $\Q_3[D]$ gives $\pi(a\Theta^\infty)=\pi(a)\theta$.

Lemma~\ref{auxvanish} now gives vanishing of the coefficients of degrees zero and one modulo $3$. These congruences hold for every auxiliary extension and smoothing set in the definition, so
\[
 \mathrm{Stick}_1(K/\Q,S,2,N)\subseteq3(\Z/3^N).
\]
The strict inclusion holds in particular for all $N$ satisfying the bound in the conjecture. It also holds if the base refined Coates--Sinnott ideal is adjoined, since its plus component is generated by
\[
 3\zeta_{\Q}(-1)(1-3)(1-7)=-3. \qedhere
\]
\end{proof}

\section{Yamazaki's generalized Birch--Tate conjecture}\label{yamasec}
We prove Yamazaki's conjectural formula by comparing the Somekawa group of a torus with weight-two cohomology and reducing the resulting order formula to ordinary Birch--Tate by Artin induction.

\subsection{Definitions and statement}
Let $T$ be a torus over $F$, with cocharacter lattice $X_*(T)$ as in Section~\ref{introyama}. Its character lattice $X^*(T)=\operatorname{Hom}_{\overline F}(T_{\overline F},\mathbb G_m)$ is its $\Z$-linear dual. Let $X$ be any Galois lattice over a number field $F$, meaning a finite free abelian group with continuous $G_F$-action. At a finite place $v$ write $k_v=k(v)$, $I_v$ for inertia in $G_{F_v}$ and $\operatorname{Frob}_v$ for arithmetic Frobenius in $G_{k_v}$. The Artin $L$-function $L_F(X,s)$ is the analytic continuation of the product over finite $v$ of the factors
\[
 \det\bigl(1-(Nv)^{-s}\operatorname{Frob}_v\mid (X\otimes_{\Z}\mathbb C)^{I_v}\bigr)^{-1}.
\]

The group $K^T(F)$ is the quotient of the direct sum of $T(E)\otimes_{\Z}E^\times$ over finite extensions $E/F$ by the projection formulas and the Weil reciprocity relations \cite[\S2.1]{Yamazaki}. Here $T(E)$ denotes the group of $E$-points. Write $\{t,b\}_{E/F}$ for the class of $t\otimes b$. For a finite extension $M/E$ write $N_{M/E}$ for the field norm. The projection formulas move the norm on one entry to restriction on the other, as in
\[
 \{t,N_{M/E}c\}_{E/F}=\{t|_M,c\}_{M/F}.
\]
For a smooth projective integral curve over $F$ with function field $A$, take $t\in T(A)$ and $b,c\in A^\times$ such that at every closed point at least one of $t,b$ extends to the local ring. For a closed point $v$ write $\operatorname{ord}_v$ for its normalized valuation. The Weil reciprocity relation sets to zero the sum over the closed points of the symbols formed by specializing the extending entry and taking the local symbol of the other entry with $c$. When both entries extend, the summand is $\operatorname{ord}_v(c)$ times the specialized symbol. The local symbol for a torus is the norm-compatible extension of the tame symbol described in \cite[\S2.1]{Yamazaki}. For $\mathbb G_m$ the symbol of $b$ with $c$ is the residue of $(-1)^{\operatorname{ord}_v(b)\operatorname{ord}_v(c)}b^{\operatorname{ord}_v(c)}/c^{\operatorname{ord}_v(b)}$.

We use the induced restrictions, norms and maps of Somekawa groups for homomorphisms of tori. For a torus $T$ over $E$, Weil restriction $\operatorname{Res}_{E/F}T$ represents $B\mapsto T(B\otimes_F E)$ on $F$-algebras. There is a natural isomorphism $K^{\operatorname{Res}_{E/F}T}(F)\simeq K^T(E)$ \cite[Lemma 2.4]{Yamazaki}. For $\mathbb G_m$, the Somekawa group is $K_2(F)$ \cite[Lemma 2.1]{Yamazaki}.

For a number field $F$, Yamazaki's subgroup $K^T(\OO_F)$ is the direct sum over $p$ of the kernels of
\begin{equation}\label{yamaorigint}
 K^T(F)\{p\}\longrightarrow \prod_{\substack{v\text{ finite}\\v\nmid p}}H^1(I_v,D_{T,p})^{G_{k_v}}.
\end{equation}
The map at $v$ is restriction to $K^T(F_v)\{p\}$, followed by Yamazaki's local identification with $H^1(F_v,D_{T,p})$ and restriction to inertia \cite[Definition 4.2, Theorem 3.2 and Remark 3.3]{Yamazaki}. For the split rank-one torus it is the usual residue condition defining $K_2(\OO_F)$.

\begin{theorem}\label{yamamain}
Let $K$ be a totally real number field and $T$ a torus over $K$ split by a totally real field. Then $K^T(\OO_K)$ is finite, and
\[
 |L_K(X_*(T),-1)|=\frac{\#K^T(\OO_K)}{\#W_T(K)}.
\]
\end{theorem}
The absolute value is the ordinary complex absolute value. Yamazaki proves the equality up to a power of two when the product-and-norm map of his Definition 2.7 is an isomorphism \cite[Theorems 1.4 and 4.8]{Yamazaki}. His Proposition~1.3 establishes that comparison when the splitting Galois group has cyclic Sylow subgroups. We prove the comparison with the torsion cohomology groups that enter the special-value formula in Theorem~\ref{yamamot}.

\subsection{Norms and the trivialization of torsors}
For a torus $U$ over a number field $F$, $H^1(F,U)$ denotes continuous Galois cohomology with coefficients $U(\overline F)$. It classifies $U$-torsors, the varieties on which $U$ acts simply transitively over $\overline F$. A class becomes zero over a field exactly when its torsor has a rational point there.

\begin{lemma}\label{yamanormlocal}
Let $k$ be a finite extension of $\Q_\ell$, let $m\geq 1$, and let $b\in k^\times$. There is a degree-$m$ extension $k'/k$ from which $b$ is a norm.
\end{lemma}
\begin{proof}
For a prime $m=q$, if $q$ divides the valuation of $b$, use the unramified extension of degree $q$, whose norm on units is surjective and multiplies valuations by $q$. Otherwise a root of $x^q-(-1)^{q+1}b$ has valuation of denominator $q$, forcing the polynomial to be irreducible. Its norm is $b$ by the constant term. Factor general $m$ into primes and apply this construction successively to norm preimages and use transitivity of the norm. The degree-one case is immediate.
\end{proof}

\begin{lemma}\label{yamanormglobal}
For a number field $F$, $m\geq1$, $b\in F^\times$ and a finite set $V$ of finite places, there exist a degree-$m$ extension $E/F$ and $c\in E^\times$ with $N_{E/F}c=b$ such that $E\otimes_F F_v$ is a field of degree $m$ for every $v\in V$. If $F$ is totally real, $E$ can be chosen totally real.
\end{lemma}
\begin{proof}
The case $m=1$ is immediate. Add a finite place to $V$ if it is empty. For each $v\in V$, use Lemma~\ref{yamanormlocal} to choose an extension $E_v/F_v$ and an element of norm $b$. Such an element may be chosen primitive. In fact, over an algebraic closure the fiber of the norm map on the Weil restriction is the locus $x_1\cdots x_m=b$ in $(\mathbb G_m)^m$. It is therefore smooth and geometrically integral of dimension $m-1$. It has an $F_v$-point, hence its local points are Zariski dense by the local implicit function theorem (a nonempty analytic open set at a smooth point is Zariski dense). There are only finitely many intermediate fields in a finite separable extension, as seen in its finite Galois closure. On a proper subfield of degree $a<m$ the norm is the $m/a$th power of the smaller field norm, so its fiber over $b$ has dimension at most $a-1$. The finite union of these proper closed subsets cannot contain all local points. A primitive norm preimage therefore has a monic irreducible polynomial of degree $m$ and constant term $(-1)^m b$.

Approximate the remaining coefficients of these polynomials simultaneously by elements of $F$, keeping the constant term fixed. Irreducibility over each $F_v$ is open near a separable irreducible polynomial by Krasner's lemma. At real embeddings, if required, approximate polynomials with $m$ distinct nonzero real roots of product $b$ at that embedding. Such polynomials exist for either sign of $b$, and the condition of distinct real roots is open. Weak approximation gives a single polynomial satisfying all these conditions. It is irreducible over $F$ because it is irreducible at a place in $V$. Adjoining a root gives $E,c$ with the stated norm and completions.
\end{proof}

For a coefficient module or torus $A$, write $\operatorname{Sha}^i(F,A)$ for the kernel of restriction from $H^i(F,A)$ to the product of $H^i(F_v,A)$ over all places $v$.

\begin{lemma}\label{yamadegree}
Let $L/F$ be a finite Galois splitting field for $U$ and put $d=[L:F]$. At a finite place $v$, restriction on $H^1(F_v,U)$ is zero to any finite extension $k/F_v$ of degree divisible by $d^2$. Also restriction $\operatorname{Sha}^1(F,U)\to\operatorname{Sha}^1(E,U)$ is zero for any finite extension $E/F$ of degree divisible by $d^2$.
\end{lemma}
\begin{proof}
Put $Y=X^*(U)$. Local Tate duality gives a perfect pairing of $H^1(F_v,U)$ with $H^1(F_v,Y)$, and global duality gives one of $\operatorname{Sha}^1(F,U)$ with $\operatorname{Sha}^2(F,Y)$ \cite[I, Corollary 2.4 and the paragraph following Corollary 4.21]{MilneADT}. These pairings of finite groups take values in $\Q/\Z$. The cup-product projection formula and the compatibility of local invariants with corestriction make restriction and corestriction adjoint. It suffices to show that corestriction on the character-lattice side vanishes in each case.

Locally choose a completion $L_z$ of $L$ in a fixed algebraic closure of $F_v$. Set $D=L_z\cap k$. The extension $L_z/F_v$ is Galois and restriction gives $\Gal(L_zk/k)=\Gal(L_z/D)$, since the restriction image has fixed field $D$ in $L_z$. Since $Y$ is constant and torsion-free over $L_zk$, $H^1(L_zk,Y)=0$ (a continuous map from a profinite group to a discrete free abelian group has finite image). Inflation-restriction identifies $H^1(k,Y)$ with $H^1(\Gal(L_z/D),Y)$. Thus every class $\beta$ comes by restriction from a class $\beta_D\in H^1(D,Y)$ killed by $[L_z:D]$, hence by $d$. As $[D:F_v]$ divides $d$, the integer $[k:D]$ is divisible by $d$. Consequently $\operatorname{Cor}_{k/D}\beta=[k:D]\beta_D=0$, proving the local assertion.

Globally take $D=L\cap E$ and $\beta\in\operatorname{Sha}^2(E,Y)$. For a constant lattice $\Z^a$ we have $H^2(LE,\Z^a)=H^1(LE,\Q/\Z)^a$ by the coefficient sequence and the vanishing of positive-degree cohomology with trivial rational coefficients. A character locally zero at every place is zero by Chebotarev, so $\beta$ restricts to zero on $LE$. Also $H^1(LE,Y)=0$. Inflation-restriction in degree two now gives $\beta$ by inflation from $H^2(\Gal(LE/E),Y)$. Since $\Gal(LE/E)=\Gal(L/D)$, this expresses $\beta$ as the restriction of a class $\beta_D\in H^2(D,Y)$ killed by $[L:D]$. Since $d\mid[E:D]$, we have $\operatorname{Cor}_{E/D}\beta=[E:D]\beta_D=0$. Transitivity and global duality prove the assertion.
\end{proof}

\begin{theorem}\label{yamatogether}
Suppose $U/F$ is a torus split at every real completion. For every $\alpha\in H^1(F,U)$ and $b\in F^\times$ there exist a finite extension $M/F$ and $c\in M^\times$ with $\alpha|_M=0$ and $N_{M/F}c=b$. If $L/F$ is a finite Galois splitting field for $U$ of degree $d$, one may take $[M:F]=d^4$. If $F$ is totally real, $M$ may be chosen totally real.
\end{theorem}
\begin{proof}
Fix such a splitting field $L/F$. The class $\alpha$ is locally zero except at finitely many places (spread the torsor and torus to smooth models away from finitely many primes and use Lang's theorem over the finite residue fields and Hensel's lemma). At real places it is zero by Hilbert 90, and at complex places it is zero. Apply Lemma~\ref{yamanormglobal} with $m=d^2$ at the finite places where it is nonzero. This gives $E/F$ and $b_E$ of norm $b$. By the local part of Lemma~\ref{yamadegree}, $\alpha|_E\in\operatorname{Sha}^1(E,U)$. Apply Lemma~\ref{yamanormglobal} once more over $E$, with degree $d^2$ and prescribed norm $b_E$. The degree of the Galois splitting field $LE/E$ divides $d$, so the global part of Lemma~\ref{yamadegree} kills $\alpha|_E$ after this second extension $M/E$. Transitivity gives $N_{M/F}c=b$, and $[M:F]=[M:E][E:F]=d^4$. Impose the real condition in both steps when $F$ is totally real.
\end{proof}

\subsection{The comparison with weight-two cohomology}
\begin{corollary}\label{yamasymbolsurj}
For any exact sequence $1\to U\to P\to T\to1$ of tori over a number field $F$ with $U$ split at every real place, the induced map $K^P(F)\to K^T(F)$ is surjective.
\end{corollary}
\begin{proof}
A generator $\{t,b\}_{E/F}$ has $t\in T(E)$ and $b\in E^\times$. Its obstruction to lifting to $P(E)$ is the connecting class $\alpha\in H^1(E,U)$. The real places of $E$ lie over real places of $F$, so Theorem~\ref{yamatogether} applies over $E$. Choose $M/E$ and $c$ as there, and lift $t|_M$ to $\widetilde t\in P(M)$. By the projection formula $\{t,b\}_{E/F}$ is the image of $\{\widetilde t,c\}_{M/F}$.
\end{proof}

\paragraph{The motivic symbol map.}
Let $F$ be a field of characteristic zero. Regard $X=X_*(T)$ as a locally constant \'etale sheaf of free abelian groups, with transfers given by trace on the lattice \cite[\S6]{MVW}. Evaluation of a cocharacter at an invertible function identifies $X\otimes\mathbb G_m$ with $T$ as \'etale sheaves. This identification respects transfers by the norm projection formula.

Write $\mathrm{DM}^{\mathrm{eff},-}_{\mathrm{Nis}}(F)$ and $\mathrm{DM}^{\mathrm{eff},-}_{\mathrm{et}}(F)$ for the categories of effective motives obtained from bounded-above complexes of Nisnevich and \'etale sheaves with transfers by inverting the projections from products with the affine line $\mathbb A^1$. Transfers are induced by finite correspondences and include the norm maps of tori along finite extensions. In the motivic category $\otimes$ denotes the derived tensor product, $\Z$ is the tensor unit and brackets indicate cohomological shifts. The theorem of Kahn--Yamazaki \cite[Equation (1.1), Theorem 11.12]{KahnYamazaki}, with the correction in \cite{KahnYamazakiCorr}, gives
\[
 K^T(F)\simeq
 \operatorname{Hom}_{\mathrm{DM}^{\mathrm{eff},-}_{\mathrm{Nis}}(F)}
 (\Z,T[0]\otimes\mathbb G_m[0]).
\]
The Nisnevich-to-\'etale change of topology is induced by exact \'etale sheafification and is symmetric monoidal \cite[14.3]{MVW}. We describe the tensor by $X$ on the \'etale side. For sheaves with transfers, the sectionwise external product followed by restriction along the diagonal induces a map from the ordinary sheaf tensor product to the underlying tensor product with transfers. Pullback to a finite separable extension commutes with the tensor with transfers. This holds on representables since the tensor of two representables is represented by the product of the schemes, and then on all sheaves by presentations and sheafification. Pullback to a finite \'etale splitting field is exact and conservative on \'etale sheaves, since the base change of every smooth test scheme is an \'etale cover. After this pullback $X$ is a finite sum of tensor units, so the comparison map is an isomorphism and tensoring by $X$ is exact. Consequently the derived tensor by $X$ is computed by the ordinary tensor on the underlying sheaves.

Write $\Z(j)_{\rm mot}$ for the \'etale sheafification of Voevodsky's weight-$j$ motivic complex. Using $\mathbb G_m[0]\simeq\Z(1)_{\rm mot}[1]$ and the multiplication of Tate complexes, the image of $T[0]\otimes\mathbb G_m[0]$ in \'etale motives is represented by
\[
 X\otimes\Z(2)_{\rm mot}[2].
\]
To identify morphisms into this object with ordinary \'etale hypercohomology, we check that the complex is $\mathbb A^1$-local. Write $\Q(2)_{\rm mot}$ and $(\Q/\Z)(2)_{\rm mot}$ for the derived tensors of $\Z(2)_{\rm mot}$ with $\Q$ and $\Q/\Z$, respectively. The coefficient triangle is
\[
 \Z(2)_{\rm mot}\longrightarrow\Q(2)_{\rm mot}
 \longrightarrow (\Q/\Z)(2)_{\rm mot}
 \longrightarrow\Z(2)_{\rm mot}[1].
\]
After tensoring the triangle with $X$, the rational term has homotopy-invariant hypercohomology by the comparison between rational Nisnevich and \'etale motives \cite[Theorem 14.24 and Proposition 14.26]{MVW}. To see this for the lattice twist, pass to a finite Galois splitting field and take invariants. On the cover the term is a direct sum of untwisted complexes, and the positive-degree Galois cohomology of the rational groups vanishes by averaging.

For torsion coefficients, $\Z/m(2)_{\rm mot}\simeq\mu_m^{\otimes 2}$ compatibly with the coefficient maps \cite[Theorem 10.3]{MVW}. Thus the twisted torsion term is the sheaf $\bigoplus_p D_{T,p}$ in degree zero. Its hypercohomology is homotopy invariant by \'etale homotopy invariance for finite locally constant coefficients and passage to filtered direct limits.

For the torsion term, derived evaluation on a smooth scheme in sheaves with transfers agrees with ordinary \'etale cohomology by \cite[Lemma 6.23]{MVW}. For the rational complex the analogous calculation uses finite rational cohomological dimension \cite[Exercise 6.25 and Corollary 14.27]{MVW}. The forgetful functor from sheaves of $\Q$-vector spaces with transfers to sheaves of abelian groups with transfers preserves injectives because rationalization is exact. The long exact sequences now give the evaluation comparison and homotopy invariance for $X\otimes\Z(2)_{\rm mot}$, including over real fields.

For an $\mathbb A^1$-local complex, morphisms from the motive of the base field can be computed before localization \cite[Lemma 9.19]{MVW}. Applying change of topology to the Kahn--Yamazaki isomorphism therefore yields
\begin{equation}\label{yamamodernmap}
 \Phi_T: K^T(F)\longrightarrow
 \mathbb H^2_{\rm et}(F,X\otimes\Z(2)_{\rm mot}),
\end{equation}
where $\mathbb H$ denotes hypercohomology. On a symbol $\{t,b\}_{E/F}$ the map takes the product of the classes of $t$ and $b$ over $E$ and then corestricts. It is compatible with restriction, corestriction and homomorphisms of tori.

\paragraph{Global comparison.}
Return to $K$ totally real and $T$ as in Theorem~\ref{yamamain}. Let $S$ contain the infinite places, the places above $p$, and those ramified in a Galois splitting field. Write $G_S(K)$ for the Galois group of the maximal extension unramified outside $S$. The module $D=D_{T,p}$ is unramified outside $S$.

\begin{lemma}\label{yamaglobalvan}
For these data, the groups $H^0(G_S(K),D)$ and $H^1(G_S(K),D)$ are finite. Moreover $H^2(G_S(K),D)=0$, including at $p=2$.
\end{lemma}
\begin{proof}
Over a totally real splitting field $L$ this is the split weight-two calculation of \cite[Propositions 4.6--4.7]{RW}, including the odd-primary version recalled there. Finiteness in degrees zero and one and vanishing in degree two persist under enlargement of $S$ by localization. Here we use the comparison between $G_S$-cohomology and \'etale cohomology with torsion coefficients at the rings of $S$-integers.

Over $K$, finiteness in degrees zero and one follows by inflation-restriction, since $H^0(G_S(L),D)$ is finite. Corestriction shows that $H^2(G_S(K),D)$ is killed by $[L:K]$. For odd $p$ the $p$-cohomological dimension is at most two, so the coefficient sequence $0\to D[p]\to D\xrightarrow{p}D\to0$ gives divisibility by $p$.

At $p=2$, the same sequence gives the exact segment
\[
 H^2(G_S(K),D)\xrightarrow{2}H^2(G_S(K),D)\to H^3(G_S(K),D[2])\to H^3(G_S(K),D).
\]
In degrees at least three, ordinary cohomology of $G_S(K)$ with $2$-primary coefficients is the direct sum of the groups at the real places \cite[Ch. VIII, \S6]{NSW}. The formula for divisible coefficients follows by filtered direct limits. At a real place, the decomposition group $C_2$ is cyclic of order two and acts trivially on both the lattice and the second twist. For a trivial $C_2$-module $A$, we have $H^3(C_2,A)=A[2]$. Thus the last map in the display is an isomorphism on each real summand and multiplication by $2$ is surjective on $H^2(G_S(K),D)$. In either case the degree-two group is $p$-divisible and killed by a fixed integer, hence zero.
\end{proof}

\begin{theorem}\label{yamamot}
For every totally real number field $K$ and every torus $T$ split by a totally real field, the map \eqref{yamamodernmap} gives a natural isomorphism
\[
 K^T(K)\simeq\bigoplus_p H^1(K,D_{T,p}).
\]
On primary torsion, restriction to finite completions away from $p$ followed by Yamazaki's local identification agrees with this comparison. Thus $K^T(\OO_K)\{p\}$ corresponds to the kernel of inertia restriction on $H^1(K,D_{T,p})$ at those places.
\end{theorem}
\begin{proof}
Restriction to a finite totally real splitting field is injective on rational hypercohomology by restriction and corestriction. Over that field the groups in degrees one and two are direct sums of the rational weight-two parts of $K_3$ and $K_2$. Both vanish by the rank theorem for $K_3$ and the torsion of $K_2$ of a totally real number field. The coefficient triangle for \eqref{yamamodernmap} therefore gives
\[
 \bigoplus_p H^1(K,D_{T,p})\xrightarrow{\ \sim\ }
 \mathbb H^2_{\rm et}(K,X_*(T)\otimes\Z(2)_{\rm mot}).
\]
Composing its inverse with $\Phi_T$ gives the comparison with Galois cohomology in the theorem.

Choose a finite totally real Galois splitting field $L/K$. The norm $P=\operatorname{Res}_{L/K}T_L\to T$ induces the sum of the induced copies of the cocharacter lattice. It is surjective on the lattices, so its kernel $U$ is a torus. Both $P$ and $U$ split over $L$. Tensoring the cocharacter sequence with $\Q_p/\Z_p(2)$ preserves exactness because the quotient lattice is free. Lemma~\ref{yamaglobalvan} gives $H^2(K,D_{U,p})=0$ by taking the direct limit over $S$. Hence $H^1(K,D_{P,p})\to H^1(K,D_{T,p})$ is onto and its kernel is the image of $H^1(K,D_{U,p})$.

The comparison for $P$ is an isomorphism by Shapiro's lemma and the split comparison over $L$. This proves surjectivity for every $T$ under consideration, so it also applies to $U$. By Corollary~\ref{yamasymbolsurj}, an element of the kernel for $T$ lifts to $K^P(K)$. Its cohomology class comes from $\bigoplus_p H^1(K,D_{U,p})$, so it lifts to $K^U(K)$ by surjectivity for $U$. The corresponding two elements of $K^P(K)$ coincide by injectivity for $P$. Their image in $K^T(K)$ is zero because $U\to P\to T$ is zero. This proves injectivity.

Let $k=K_v$ be a finite completion with residue characteristic different from $p$, and put $D=D_{T,p}$. Local Tate duality identifies the dual of $H^2(k,D)$ with $H^0(k,X^*(T)\otimes\Z_p(-1))$. This group is zero because the lattice is constant over a finite splitting field and the cyclotomic image there is infinite. The groups $H^0(k,D)$ and $H^1(k,D)$ are finite. To see this, first pass to a finite Galois splitting field of $T$. In the split case $H^0$ is finite because Frobenius acts by $q^2$, where $q$ is the residue cardinality. The unramified part of $H^1$ vanishes because multiplication by $q^2-1$ on the divisible coefficient group is surjective. Tame inertia gives the remaining part as the Frobenius invariants of copies of $\Q_p/\Z_p(1)$, which are finite. Inflation-restriction then gives finiteness over $k$.

The coefficient triangle obtained by inverting $p$ identifies the degree-two $p$-primary torsion of $X_*(T)\otimes\Z(2)_{\rm mot}$ over $k$ with $H^1(k,D)$. Indeed, the degree-one group after inverting $p$ is $p$-divisible and has zero image in this finite $p$-group. Choose a power $m$ of $p$ killing $H^1(k,D)$, and write $T[m]$ for the $m$-torsion of $T(\overline k)$. The sequence $0\to D[m]\to D\xrightarrow{m}D\to0$ gives an isomorphism
\[
 \partial_m\colon H^1(k,D)\xrightarrow{\ \sim\ }H^2(k,T[m]\otimes\mu_m),
\]
using $H^2(k,D)=0$ and $D[m]=X_*(T)\otimes\mu_m^{\otimes 2}$. To relate the two connecting maps, compare the coefficient sequences
\[
\begin{array}{ccccccccc}
0&\longrightarrow&\Z&\longrightarrow&\Z[1/p]&\longrightarrow&\Z[1/p]/\Z&\longrightarrow&0\\
 &&\downarrow &&\downarrow &&\Vert\\
0&\longrightarrow&\Z/m&\longrightarrow&\Z[1/p]/\Z&\xrightarrow{m}&\Z[1/p]/\Z&\longrightarrow&0.
\end{array}
\]
The left map is reduction modulo $m$, the middle map is $x\mapsto x/m+\Z$, and the lower injection sends $1$ to $1/m+\Z$. Tensoring with $X_*(T)\otimes\Z(2)_{\rm mot}$ in the derived sense shows that $\partial_m$ corresponds to reduction of the weight-two class modulo $m$.

The reduction of the motivic symbol \eqref{yamamodernmap} is the cup product of the two Kummer classes followed by corestriction. The same finite symbol is the reduction used to construct Yamazaki's comparison \cite[Review 2.6, Lemma 3.1(4), Theorem 3.2 and Remark 3.3]{Yamazaki}. The coefficient diagram applies to his weight-two complex as well, by its finite-coefficient triangle. Since $\partial_m$ is injective, the two local maps on primary torsion agree. Naturality under restriction and Yamazaki's Definition~4.2 give the assertion about $K^T(\OO_K)\{p\}$.
\end{proof}

\subsection{Localization and isogenies}
Keep $K,T,p,S$ and $D=D_{T,p}$ as in the global comparison.

\begin{lemma}\label{yamaloc}
Put $C_v(D)=H^1(I_v,D)^{G_{k_v}}$ for a finite place $v\nmid p$. These groups are finite, and the sequence
\[
 0\longrightarrow K^T(\OO_K)\{p\}\longrightarrow H^1(G_S(K),D)
 \longrightarrow\bigoplus_{\substack{v\in S\text{ finite}\\v\nmid p}}C_v(D)\longrightarrow0
\]
is exact.
\end{lemma}
\begin{proof}
The local argument in Theorem~\ref{yamamot} gives $H^2(K_v,D)=0$ and finiteness of $H^1(K_v,D)$, and applies to every torus over a finite extension of $\Q_\ell$ with $\ell\ne p$. The inertia spectral sequence and the cohomological dimension one of $G_{k_v}$ give surjectivity of $H^1(K_v,D)\to C_v(D)$, hence finiteness.

Let $L/K$ be a totally real Galois splitting field and choose a place $w$ above each $v$ occurring in the sum. Local corestriction $H^1(L_w,D)\to H^1(K_v,D)$ is onto. Indeed, the norm from the Weil restriction of $T_{L_w}$ has a torus kernel. Its cocharacter sequence tensored with $\Q_p/\Z_p(2)$ gives the surjectivity by Shapiro's lemma and local degree-two vanishing. Lift a prescribed $C_v(D)$ class first to $H^1(K_v,D)$, then to $H^1(L_w,D)$. In the split case the unramified degree-one group is zero, so these lifts are determined by their inertia classes.

Over $L$ the split localization sequence \cite[Proposition 4.7 and the odd-primary analogue stated there]{RW} realizes these finitely many inertia classes by a global class, with zero inertia classes at the other finite places away from $p$. Corestrict this class to $K$. The compatibility of corestriction with localization gives the desired images at $S$ and zero inertia restrictions outside $S$. Since $D$ is unramified outside $S$, those restrictions characterize the image of $H^1(G_S(K),D)$ by inflation-restriction. Theorem~\ref{yamamot} identifies the kernel of the map to the sum with $K^T(\OO_K)\{p\}$.
\end{proof}

\begin{theorem}\label{yamaisog}
For isogenous tori $T_1,T_2$ over $K$ split by totally real extensions, the ratio $\#K^{T_i}(\OO_K)\{p\}/\#H^0(K,D_{T_i,p})$ is independent of $i$ for every prime $p$.
\end{theorem}
\begin{proof}
Let $D_i=D_{T_i,p}$ for $i=1,2$. An isogeny $T_1\to T_2$ is injective on cocharacter lattices with finite cokernel. Tensoring with the divisible weight-two coefficient group gives an exact sequence $0\to A\to D_1\to D_2\to0$. The kernel $A$ is finite and $p$-primary since the lattice cokernel is finite. Choose a common $S$. Complex conjugation acts trivially on all three modules. By Lemma~\ref{yamaglobalvan}, taking orders in the global long exact sequence reduces invariance of $\#H^1(G_S(K),D_i)/\#H^0(G_S(K),D_i)$ to
\[
 \frac{\#H^0(G_S(K),A)\#H^2(G_S(K),A)}{\#H^1(G_S(K),A)}=1.
\]
The ordinary Euler characteristic formula identifies this quotient with $\prod_{v\mid\infty}\#A^{G_{K_v}}/\#A$ over a totally real field \cite[I, Theorem 5.1 and footnote 13]{MilneADT}. Each real decomposition group acts trivially on $A$, so every factor equals one, including at $p=2$.

For $v\nmid p$, inertia has $p$-cohomological dimension at most one, and its degree-one cohomology with finite $p$-primary coefficients is finite because the wild subgroup is pro-$\ell$ for the residue characteristic $\ell\ne p$, and the tame quotient has procyclic $p$-part. The coefficient sequence gives an exact sequence
\[
 0\to B\to H^1(I_v,D_1)\to H^1(I_v,D_2)\to0
\]
with $B$ a finite quotient of $H^1(I_v,A)$. The inertia spectral sequence gives $H^1(G_{k_v},H^1(I_v,D_1))=0$, by the vanishing of $H^2(K_v,D_1)$. Taking residue-field cohomology then gives
\[
 0\to B^{G_{k_v}}\to C_v(D_1)\to C_v(D_2)\to H^1(G_{k_v},B)\to0.
\]
On a finite module the kernel and cokernel of Frobenius minus one have the same cardinality, so the two $C_v$ groups have equal orders. Lemma~\ref{yamaloc} now gives the asserted invariance.
\end{proof}

\begin{proof}[Proof of Theorem~\ref{yamamain}]
For each prime $p$ set $R_p(T)=\#K^T(\OO_K)\{p\}/\#H^0(K,D_{T,p})$. The groups in this ratio are finite by Lemmas~\ref{yamaglobalvan} and \ref{yamaloc}. The ratio is multiplicative under products and invariant under isogenies by Theorem~\ref{yamaisog}.

Fix a totally real Galois splitting field $L/K$. A quasi-trivial torus split by $L$ is a product of tori $\operatorname{Res}_{M/K}\mathbb G_m$ with $M$ an intermediate field of $L/K$. By Artin induction the rational character of $X_*(T)$ is a rational combination of permutation characters of $\Gal(L/K)$. Clearing denominators and moving negative terms to the other side gives a positive integer $m$ and quasi-trivial tori $P,Q$ with $T^m\times P$ isogenous to $Q$. The Artin $L$-functions obey the same multiplicative relation.

For $T'=\operatorname{Res}_{M/K}\mathbb G_m$, Shapiro and the decomposition of the local conditions over the places of $M$ give
\[
 W_{T'}(K)=W_2(M),\qquad K^{T'}(\OO_K)=K_2(\OO_M).
\]
Artin formalism gives $L_K(X_*(T'),s)=\zeta_M(s)$, and $M$ is totally real. Thus the Artin induction relation expresses $|L_K(X_*(T),-1)|^m$ as a positive rational quotient of zeta values in absolute value. For a positive rational number $x$, its $p$-part means $p^{v_p(x)}$. Birch--Tate identifies the $p$-part of $|L_K(X_*(T),-1)|^m$ with $R_p(T)^m$.

Since $W_T(K)$ is finite, the equality of prime parts shows that the finite primary groups of $K^T(\OO_K)$ vanish for all but finitely many $p$. Thus $K^T(\OO_K)$ is finite. Multiplying the prime parts gives $|L_K(X_*(T),-1)|^m=(\#K^T(\OO_K)/\#W_T(K))^m$. Taking the positive $m$th root proves the theorem.
\end{proof}

\end{document}